\documentclass[11pt]{amsart}
\usepackage{amsmath,amsfonts,latexsym,amssymb,amscd, graphicx,enumerate,hyperref, xcolor}

\newcommand{\bpf}[1][Proof]{{\noindent {\sc #1: }}}
\newcommand{\epf}{{{\hfill $\Box$ \smallskip}}}
\newcommand{\ONE}{{\mathbf{1}}}
\newcommand{\N}{{\mathbb N}}

\newcommand{\Fc}{\mathcal{F}}
\newcommand{\Pp}{\mathsf{P}}
\newcommand{\Z}{{\mathbb Z}}

\newcommand{\E}{\mathsf{E}\,}

\newcommand{\R}{{\mathbb R}}

\newcommand{\HH}{{\mathbb H}}

\newcommand{\Ec}{{\mathcal E}}

\newcommand{\Gc}{{\mathcal G}}
\newcommand{\Nc}{{\mathcal N}}
\newcommand{\Sc}{{\mathcal S}}

\newcommand{\Leb}{\mathop{\mathrm{Leb}}}
\newcommand{\flow}{S}
\newcommand{\LO}{\Phi}

\newcommand{\eps}{{\varepsilon }}

\newcommand{\id}{\mathop{\mathrm{Id}}}
\newcommand{\Sm}{\mathsf{N}}
\newcommand{\Tm}{\mathsf{T}}

\newcommand{\EventGlobalSolution}{\tilde\Omega}

\newtheorem{theorem}{Theorem}[section]
\newtheorem{remark}[theorem]{Remark}
\newtheorem{lemma}[theorem]{Lemma}
\newtheorem{corollary}[theorem]{Corollary}

\makeatletter
\newcommand{\cond}[2]{
  \def\@currentlabel{#1}\label{#2}\textup{(#1)}}
\makeatother

\numberwithin{equation}{section}

\begin{document}
\title[Hyperbolicity of Burgers minimizers]{Hyperbolicity of one-sided minimizers for the noncompact Burgers equation with random kick forcing}
\author{Yuri Bakhtin}
\address{Department of Mathematics, Courant Institute, New York University, 251 Mercer St, New York, NY, 10012, USA}
\email{bakhtin@cims.nyu.edu}
\begin{abstract} In the context of the inviscid Burgers equation with random kick forcing, we prove exponential convergence of one-sided minimizers of the Lagrangian action to each other in reverse time.  We also prove positivity of the Lyapunov exponent of the linearization along one-sided minimizers.
Since one-sided minimizers are not typical trajectories of the Lagrangian flow,  the well-known tools used to prove positivity of Lyapunov exponents do not apply, and we develop a new approach.  
\end{abstract}
\maketitle

\tableofcontents

\section{Introduction}
The main goal of this paper is to establish exponential convergence of one-sided minimizers of the Lagrangian action to each other in the context of the inviscid Burgers equation with space-time stationary random kick forcing on the real line, the model introduced in~\cite{kickb:bakhtin2016}.  

\subsection{Inviscid Burgers equation with random forcing. One-sided minimizers. Hyperbolicity.}
The inviscid Burgers equation is 
\begin{equation}
\label{eq:Burgers}
\partial_t u(t,x)+\partial_x\left(\frac{u^2(t,x)}{2}\right)=\partial_x F(t,x).
\end{equation}
In fluid dynamics terms,  $u(t,x)$ is the velocity of the particle located
at point $x\in\R$ at time $t\in\R$, and 
$f(t,x)=\partial_x F(t,x)$  is the external forcing term describing the acceleration of the particle at time $t$ at point $x$. 
The Burgers equation is an archetypal equation for shock formation. Classical solutions of~\eqref{eq:Burgers} develop shocks in finite time, and there are many weak solutions. However, the physically relevant solutions for the Cauchy problem are uniquely defined. They can be obtained either through a viscosity regularization or by a variational principle through the Hopf--Lax--Oleinik formula. The minimizing paths in the variational representation can be viewed as trajectories of fluid particles whose velocities are tracked by the solutions.

The ergodic theory of the Burgers equation with white-in-time forcing was studied first on the circle starting with the seminal paper~\cite{ekms:MR1779561}, and then it was extended to the torus in higher dimensions in \cite{Iturriaga:MR1952472}, where a family of invariant measures indexed by the average velocity was obtained. 
In~\cite{yb:MR2299503}, existence
and uniqueness of an invariant distribution for the Burgers dynamics with random boundary conditions were proved. 

The long-term behavior of  solutions is tightly related to the behavior of long and infinite minimizers of random Lagrangian action. 
The compactness of the space helped to study contracting properties of the solution flow and  of the backward flow of minimizers.  Extending this program to the noncompact situation was an open problem for a while.  

For the Burgers equation on the entire line and random Poissonian forcing with intensity decaying at infinity, existence and uniqueness of an invariant distribution in the class of bounded (at every  time) velocities was proved in~\cite{Bakhtin-quasicompact}. 

The Burgers equation with truly noncompact space-time stationary Poisson forcing was considered in~\cite{BCK:MR3110798}, where existence and uniqueness of an invariant measure for restrictions of the dynamics to solutions with fixed average velocity was proved. 

In each of those cases, the One Force --- One Solution Principle (1F1S) was established. This means that each stationary distribution is the distribution of a global ({\it aka} eternal or ancient) solution given by a functional of the history of the noise. In other words, in the stationary regime, at any time, the velocity field is a unique one compatible with the history of the noise. In addition, these global solutions serve as (pullback) attractors, and these papers describe their basins of attraction (sets of initial conditions that, if exposed to the same noise history, synchronize to these global solutions).   

\medskip

A central role in the analysis of the global solutions in all these cases is played by one-sided semi-infinite Lagrangian action minimizers. For each time $t$, these are infinite trajectories defined on the past with respect to~$t$ whose restrictions on any one-sided interval are action minimizers. The global solution $u^v_t(x)$ with average $v$ at time $t$ and point $x$
is then given by
\[
u^v_t(x)=\partial_s\gamma^t_s(x)\Big|_{s=t}\ ,
\]
where $(\gamma^t_s(x))_{s\le t}$ is the one-sided minimizer with asymptotic slope $v$ and endpoint $(t,x)$.  A large part of the program in the papers cited above is to show that with probability $1$, for each $t$, and all but countably many points (shocks) $x$ at a given $t$,  $\gamma^t_s(x)$ is defined uniquely.

In the compact situation, an important part of the picture was the exponential convergence of one-sided minimizers to each other (and to a special two-sided global minimizer) in the infinite past. 
This exponential convergence can be interpreted as hyperbolicity of the Lagrangian flow near the two-sided minimizer and the positivity of the associated Lyapunov exponent. Moreover, the graph of the global solution $(x,u^v_t(x))$ can be viewed as a subset of the unstable manifold of the two-sided minimizer. 

For the Poissonian forcing on the entire real line considered in~\cite{Bakhtin-quasicompact} and~\cite{BCK:MR3110798}, instead of converging to each other exponentially, every pair of one-sided minimizers coalesces at some Poissonian point in a finite time, thus sharing an infinite tail.   

Hyperbolicity is interesting from the dynamical systems point of view, and both hyperbolicity and finite-time coalescence are useful since with their help one can compare infinite actions of infinite paths to each other and define global solutions  of the Hamilton--Jacobi--Bellman equation
\begin{equation}
\label{eq:Hamilton-Jacobi-forced}
\partial_t U(t,x)+\frac{(\partial_x U(t,x))^2}{2}=F(t,x)
\end{equation}
(where the potential $U(t,x)$ is related to the solution of the Burgers equation by $u(t,x)=\partial_xU(t,x)$) via Busemann functions. The Busemann function for two points $(t,x)$ and $(t,y)$ is the 
limit of differences in action of the restriction of one-sided minimizers with these endpoints to the time interval $[s,t]$ as $s\to-\infty$.

Finite-time coalescence of minimizers implies that Busemann functions can simply be computed as action differences of the two finite pieces of minimizers, which is a nice feature that cannot possibly hold for truly continuous forcing. 

In \cite{kickb:bakhtin2016}, a similar program was carried out for 
a truly space-continuous model with space-time stationary white random kick forcing applied at integer times on the real line. Although it is believed  (see, e.g., \cite{Bakhtin-Khanin-non:MR3816628} where a whole ergodic program and the related KPZ scaling program are presented for stochastic HJB equations) that in the setting considered in~\cite{kickb:bakhtin2016} and in much broader space-continuous settings, exponential convergence of one-sided minimizers to each other must hold, in  \cite{kickb:bakhtin2016}, we were able to prove, using a lack-of-space soft argument,  only a much weaker estimate for closeness of distinct one-sided minimizers:
\begin{equation}
  \label{eq:weak-hyperbolicity}
\liminf_{k\to-\infty}\frac{|\gamma^1_k-\gamma^2_k|}{|k|^{-1}}=0.
\end{equation}
This estimate only guarantees that minimizers get close to each other only at certain times, and the distance between them at those times is only guaranteed to be $o(|k|^{-1})$ instead of the conjectured exponential bound. In~\cite{kickb:bakhtin2016}, this (weaker than hyperbolicity) property was still shown to give rise to global solutions 
of~\eqref{eq:Burgers} and~\eqref{eq:Hamilton-Jacobi-forced}, since it turned out that one can define Busemann functions as limits along appropriate sequences of times (where the minimizers get close to each other). Thus, for the purposes of the ergodic program the weaker property~\eqref{eq:weak-hyperbolicity} was sufficient, but the issue of hyperbolicity was not resolved.

Meanwhile, a concise proof of hyperbolicity for one-sided minimizers on the circle was obtained in \cite{Boritchev-Khanin}.
In~\cite{KeZhang-Khanin:MR3681391}, hyperbolicity near the global minimizers was established on the torus. These results were used to prove exponential mixing for the stochastic Burgers equation on the circle in~\cite{Boritchev:MR3768996} and on the torus in~\cite{Iturriaga-Khanin-Zhang:MR4147697}.

\subsection{The main results of this paper}\label{sec:results-in-words}
The main result of this paper is Theorem~\ref{thm:exp-convergence},
where we show that if one imposes a fairly nonrestrictive assumption (Assumption~\ref{cond:A}) in addition to the kick forcing setting of~\cite{kickb:bakhtin2016}, then for each asymptotic slope $v$, the distance between every pair of the one-sided minimizers converges to zero exponentially in reverse time. We extend this convergence to the 2-component Lagrangian flow in Theorem~\ref{thm:exp-convergence-for-2d-system}. We also prove that the linearization of the Lagrangian flow has positive Lyapunov exponent along almost every one-sided minimizer in Theorem~\ref{thm:positive-L-exp-linear} and Corollary~\ref{cor:Lyap-pos}.

In our proof we use properties of global solutions and one-sided minimizers obtained in~\cite{kickb:bakhtin2016}. 

One of the main ideas is similar to that of~\cite{Boritchev-Khanin} and extends it to the noncompact case. By estimating the rate at which trajectories or particles get absorbed into shocks we prove that the density of the set of particles not absorbed into shocks over an interval of length $n$ exponentially decreases in~$n$. This will imply exponential convergence of minimizers to each other if we know that they are not separated by shocks at infinitely many times in the past. The latter separation property would imply existence of global shocks, and the remaining part of the paper concerns proving the nonexistence of global shocks. 

The new idea in the proof of nonexistence of global shocks is to control the density of shocks in solutions with their average turning numbers that we introduce. One can track how these turning numbers change under random kicks and under the Lax--Oleinik step, and their behavior turns out to be stationary. This analysis allows us to conclude that the average density of shocks (per unit length) is finite. 
Stationarity and finiteness of this density imply that global shocks never merge. Meanwhile, we can show that neighboring global shocks merge with a positive rate. The emerging contradiction  completes the proof.

The idea of controlling the number of shocks by counting oscillations of the initial velocity field is not new. 
In~\cite{Tadmor-Tassa:MR1239926}, \cite{Murdza-Nguyen:MR4637092},  the number of shock curves was controlled by the number of inflection points of the initial velocity profile. This quantity does not behave well under forcing, and these deterministic results require smooth initial data.  The turning numbers that we introduce are defined for discontinuous $u$, and they can be controlled both under random kicks and under the Lax--Oleinik step. They are related to the lap number of~\cite{Milnor-Thurston:MR970571} and~\cite{Matano:MR672070}.

\subsection{Related literature}
Besides the papers mentioned above, we should mention the Lagrangian chaos (positivity of Lyapunov exponents)
results for incompressible flows of fluid dynamics~\cite{Bedrossian-Blumenthal-Punshon-Smith:MR4404792} using Furstenberg's theory. It is worth noting that similar results for typical trajectories in the Lagrangian flow associated with the Burgers equation can be obtained easily, and we discuss this at the end of Section~\ref{sec:main-results}. However, this approach does not apply to the problem of hyperbolicity along one-sided minimizers since they are not typical trajectories of the Lagrangian flow. Instead, they are determined by the entire history of the forcing. Thus, the linearization of the flow near them cannot be viewed as a product of i.i.d.\ random matrices.

We should also mention closely related work on the stochastic Burgers equation and other HJB equations with positive viscosity. The compact case was studied in~\cite{Sinai:MR1117645},~\cite{Gomes-Iturriaga-Khanin:MR2241814} and~\cite{Khanin-Zhang-Zhang:MR4531776}. The noncompact space-time stationary case was studied 
in~\cite{Bakhtin-Li:MR3911894}, \cite{Bakhtin-Li:MR3856947}, \cite{JRAS:https://doi.org/10.48550/arxiv.2211.06779}. In these models, the role of minimizers is played by directed polymer measures. In fact,  variational problems can be viewed as the zero-temperature versions of positive temperature problems for Gibbs measures. The role of one-sided minimizers is played by infinite volume polymer measures, and the role of hyperbolicity is played by the asymptotic overlap of marginals of these measures. In~\cite{Bakhtin-Khanin-non:MR3816628}, a program for general HJB equations with nonquadratic Hamiltonians was suggested in terms of generalized HJB polymers obtained as solutions of stochastic control problems.  

We also must mention that similar problems have been considered in the context of Busemann functions for First and Last Passage Percolation (FPP and LPP). In fact, in~\cite{BCK:MR3110798} the LPP ideas going back to~\cite{CaPi}, \cite{CaPi-ptrf}, \cite{Wu}, \cite{HoNe}, \cite{HoNe2}, \cite{HoNe3} were used. See~\cite{JRaS:MR4612098} for an analysis of Busemann functions of LPP on the $\Z^2$ lattice.

{\bf Acknowledgments.}  Anthropic's LLM Claude was used at various stages of this project. The entire paper (all the  statements, definitions, proofs, etc.) was written by myself but a large part of it follows the ideas that I learned by sequentially prompting Claude (I did not explicitly use any agentic flows). In particular, the idea to use turning numbers was eventually suggested by Claude in response to my search for a quantity that would help to control the shock density. 

I am grateful to NSF for partial support through grant DMS-2246704.

\section{The setting and main results}
We begin by recalling the setting of~\cite{kickb:bakhtin2016} although for the purpose of this paper 
we will need only several main conclusions, and these conclusions hold for a broader class of models. 
We only recall elements of~\cite{kickb:bakhtin2016} relevant for this paper.

\subsection{The setting.}

Throughout the paper, we will work with random functions such as 
$F_\omega(n,x)$, where we think of $n\in\Z$ as the time argument and $x\in\R$ as the spatial argument. We often give the time argument as a lower index and we often omit the outcome argument $\omega\in\Omega$:
\[F_n(x)=F(n,x)=F_{n,\omega}(x)=F_\omega(n,x).\]

\medskip

In~\cite{kickb:bakhtin2016}, the external random potential is given by 
\[
\sum_{n\in\Z} F_{n,\omega}(x)\delta(t-n),
\]
where $\delta(\cdot)$ is Dirac's delta function 
and the random potential $(F_{n,\omega}(x))_{(n,x)\in\Z\times\R}$ is given by a shot-noise random field.
Namely,
\begin{equation*}
F_\omega(n,x)=\sum_{i}\xi_{n,i} \phi\left(\frac{x-\eta_{n,i}}{\kappa_{n,i}}\right), \quad n\in\Z,\ x\in\R, 
\end{equation*}
where for each $n\in\Z$, $\{\eta_{n,i}\}_{i\in\N}$ is a Poisson point field on $\{n\}\times\R$ driven by the Lebesgue measure, 
$\phi:\R\to\R$ is a differentiable even
function supported by $[-1,1]$ and not identically equal to $0$; each Poisson point is equipped with amplitudes
 $(\xi_{n,i})_{i\in\N}$ and scaling factors $(\kappa_{n,i})_{i\in\N}$. Amplitudes and scaling factors  are called marks. These are i.i.d.\ sequences bounded by $1$, mutually independent of each other and the point configuration $\{\eta_{n,i}\}$. The r.v.'s $\xi_{n,i}$ are required to take both positive and negative values with positive probability; the r.v.'s $\kappa_{n,i}$ are positive.   
 All these objects are required to be mutually independent over $n\in\Z$. 

There is no canonical enumeration of Poissonian points, so a more rigorous definition in terms of marked Poisson processes is given in~\cite{kickb:bakhtin2016}.
 We consider the Poisson point process $(\tau,\eta,\xi,\kappa)$
on $\Z\times\R\times[-1,1]\times(0,1]$ with driving measure
\begin{equation}
\label{eq:driving-measure}
\mu(dn\times dx\times dv\times du)=P_\tau(dn)\times P_\eta(dx) \times P_\xi(dv) \times P_\kappa(du),
\end{equation}
where $P_\tau$ is the counting measure on $\Z$, $P_\eta$~is the Lebesgue measure on $\R$, $P_\xi$~is a Borel measure on $[-1,1]$ such that 
$P_\xi(0,1]>0$ and $P_\xi[-1,0)>0$, and $P_\kappa$ is a Borel measure on $(0,1]$.
The random kick potential is then defined by
\begin{equation}
\label{eq:shot-noise-definition}
F_{n,\omega}(x)=\sum_{\eta,\xi,\kappa: (n,\eta,\xi,\kappa)\in \omega}\xi \phi\left(\frac{x-\eta}{\kappa}\right),\quad (n,x)\in\Z\times\R.
\end{equation}

It is also explained in
~\cite{kickb:bakhtin2016} how to define this random potential  
on a probability space~$(\Omega,\Fc,\Pp)$ so that each $\omega\in\Omega$ is identified with a locally finite collection of Poissonian points $(\tau,\eta,\xi,\kappa)$, where $\tau\in\Z$ is the time,
$\eta\in\R$ is the spatial location of the Poisson point and  $\xi$ and $\kappa$ are marks (amplitude and scaling). Let us modify $\Omega$ and narrow it down to the set of configurations $\omega$
such that
\[
\lim_{R\to\infty}\sup_{|x|\le R}\frac{\nu_{n,\omega}(x)}{R}=0,
\]
where $\nu_{n,\omega}(x)$ denotes the number of Poissonian points $(\tau,\eta,\xi,\kappa)\in\omega$ with $\tau=n$ and $|\eta-x|\le 1$.
Under this definition, for every $(n,x)\in\Z\times\R$ and every $\omega\in\Omega$,
the sum in~\eqref{eq:shot-noise-definition} contains only finitely many nonzero terms, and, moreover,  for all $n\in\Z$ and  $\omega\in\Omega$, 
\begin{equation}
  \label{eq:F-sublinear}
\lim_{|x|\to\infty}\frac{F_\omega(n,x)}{|x|}=0.
\end{equation}
Under this definition, $(F_{n,\omega})_{n\in\Z}$ is an i.i.d.\ sequence of stationary processes with finite dependence range, and the space $\Omega$ is invariant under space-time shifts $\Theta^{m,w}$, $m\in\Z$, $w\in\R$
sending each marked Poissonian point $(\tau,\eta,\xi,\kappa)$
to 
$(\tau-m,\eta-w,\xi,\kappa)$. In particular, it is invariant under the time shifts $\theta^m$ defined by 
\begin{equation}
  \label{eq:time-shift}
  \theta^m \omega = \Theta^{m,0}\omega,\quad m\in\Z.
\end{equation}  
Moreover, the measure $\Pp$ is invariant under those transformations, which means that $F(\cdot)$ is a space-time stationary process, i.e., the distribution of $(F_{m+\cdot}(w+\cdot))$ coincides with that of $F$ for all $(m,w)\in\Z\times\R$.

To state the main variational problem for paths in the  random environment defined by $F_\omega$, for $n_0,n_1\in\Z$ such that $n_0<n_1$, we let
\begin{align*}
 \Gamma^{n_0,n_1}&=\{\gamma=(\gamma_{n_0},\ldots,\gamma_{n_1})\},
 \\ 
 \Gamma^{n_0,n_1}(x_0,x_1)&=\{\gamma\in\Gamma^{n_0,n_1}:\, \gamma_{n_0}=x_0,\ \gamma_{n_1}=x_1\},\quad x_0,x_1\in\R.
\end{align*}

We define the action of a path $\gamma\in\Gamma^{n_0,n_1}$ by
\begin{equation*}
A_\omega^{n_0,n_1}(\gamma)=S^{n_0,n_1}(\gamma)+F_\omega^{n_0,n_1}(\gamma),
\end{equation*}
where
\begin{align*}
S^{n_0,n_1}(\gamma)&=\frac{1}{2}\sum_{k=n_0}^{n_1-1}(\gamma_{k+1}-\gamma_k)^2,
\\
F_\omega^{n_0,n_1}(\gamma)&=\sum_{k=n_0}^{n_1-1}F_{k,\omega}(\gamma_k).
\end{align*}
We define the minimal action between two points $x_0,x_1\in\R$ at two times $n_0,n_1$ satisfying $n_0<n_1$ by 
\[
A^{n_0,n_1}(x_0,x_1)=\inf \{A^{n_0,n_1}(\gamma):\, \gamma\in \Gamma^{n_0,n_1}(x_0,x_1) \}.
\]

We say that a path $\gamma\in\Gamma^{n_0,n_1}(x_0,x_1)$ is a minimizer if $A^{n_0,n_1}(\gamma)=A^{n_0,n_1}(x_0,x_1)$. 

We will also need  semi-infinite paths $\gamma=(\ldots,\gamma_{n-2},\gamma_{n-1},\gamma_n)$. The point $(n,\gamma_n)$ is called the endpoint of this path.
The action of a semi-infinite path is infinite but we say that such a path is a one-sided (backward) minimizer if all of its restrictions on finite time-intervals are minimizers.
We say that a semi-infinite path $\gamma$ has asymptotic slope $v$ if 
\[\lim_{k\to-\infty}\frac{\gamma_k}{k}=v.\]

In order to construct global/eternal/ancient solutions of the Burgers equation with external random potential $F$,
families of one-sided minimizers were constructed in~\cite[Theorem~3.3 and Lemma~7.9]{kickb:bakhtin2016}. To state the following result, we define $\Gc_n$ as the $\sigma$-algebra generated by the restrictions of configurations
$\omega$ to points with time component not exceeding $n\in\Z$.

\begin{theorem}[\cite{kickb:bakhtin2016}] \label{thm:basics-on-minimizers}
 For every $v\in\R$ there is a set of full measure $\Omega'=\Omega'_v$ such that for all $\omega\in\Omega'$ 
 the following holds true:
 \begin{enumerate}
 \item 
 For all $(n,x)\in\Z\times\R$, there is a backward minimizer  with endpoint $(n,x)$ and asymptotic slope~$v$.
 \item For
all  except countably many $(n,x)\in\Z\times\R$, the backward minimizer with endpoint $(n,x)$ and asymptotic slope~$v$ is unique. 
\item \label{it:minimizers-monotone-backw-map} These minimizers are ordered. For all $k\le n$, there is a (strictly) increasing right-continuous function 
$\gamma^{v,n}_{k,\omega}:\R\to\R$ such that $(\gamma^{v,n}_{k,\omega}(x))_{k\le n}$ 
and $(\gamma^{v,n}_{k,\omega}(x-))_{k\le n}$
are the rightmost and the leftmost one-sided minimizers with endpoint $(n,x)$. Uniqueness (where these two minimizers coincide) holds iff 
$\gamma^{v,n}_{k,\omega}$ is continuous at $x$. For every $n$, the functions  $\gamma^{v,n}_{k,\omega}$ are $\Gc_{n-1}$-measurable.
\item For any two minimizers with distinct endpoints, either one of them is a restriction of the other, or they do not intersect.   

\item 
Any two one-sided minimizers $\gamma^1,\gamma^2$ 
with asymptotic slope $v$ satisfy
\begin{equation}
\label{eq:weak-hyperb}
\liminf_{k\to-\infty}\frac{|\gamma^1_k-\gamma^2_k|}{|k|^{-1}}=0.
\end{equation}
\end{enumerate}
\end{theorem}

The main goal of this paper is to prove much stronger statements on the joint behavior of minimizers. To state our main results we need to introduce a certain mild restriction on the kernel $\phi$ in terms of its derivative.

\subsection{Nonoscillatory assumption on the kernel $\phi$}
\label{sec:assumption-A}

For a finite sequence of real numbers $a=(a_1,\dots,a_r)$ let $\Sm(a)$ be the number of sign changes in the sequence obtained from $a$ by deletion of all zero entries. 
 For a function $h$ defined on an interval $I\subset\R$ and a finite set $X=\{x_0<x_1<\dots<x_r\}\subset I$, we let $\Delta_{X}h=(h(x_i)-h(x_{i-1}))_{i=1}^r$ and define the turning number of $h$ on $I$ by
\[
T(h,I)=\sup\bigl\{\Sm(\Delta_{X}h):\ X\subset I\ \text{finite}\bigr\}\in\{0,1,2,\dots\}\cup\{\infty\}.
\]  
If $I$ is empty or a single point, we set $T(h,I)=0$. Thus $T(h,I)$ is the number of times $h$ changes its direction of monotonicity on $I$.  For a continuous $h$ whose domain is the union of finitely many intervals on each of which $h$ is strictly monotone, $T(h,I)$ is the number of turning points, or strict local extrema inside $I$.  Thus it is related to the lap number of a function introduced in~\cite{Milnor-Thurston:MR970571}, but our definition is
more convenient because it applies to functions with discontinuities.

We write $\id$ for the identity function of $\R$, so that $h-c\id$ is the function $x\mapsto h(x)-c x$. We also introduce 
\begin{equation}
  \label{eq:turning-def}
T(h,c,I)=T(h- c\id, I).
\end{equation}
It is useful to think of $c$ in this definition as a level. If $h$ is differentiable, then $T(h,c,I)$ is the number of sign changes of $h'-c$ on $I$.

\medskip
The following will be a standing assumption in this paper:

\medskip
\begin{itemize}
\item[\cond{A}{cond:A}] 
The kernel $\phi$ is differentiable on $\R$ and $M_\phi<\infty$, where
\begin{equation}
  \label{eq:M_phi}
M_\phi=\sup_{c\in\R}T\bigl(\phi',c,\R\bigr).
\end{equation}
\end{itemize}
\bigskip

We study various properties of turning numbers in Section~\ref{sec:turning-basics}. In particular, Lemma~\ref{lem:turning}\eqref{it:continuity} implies that under assumption~\eqref{cond:A}, $\phi\in C^1$. 

If the second derivative of $\phi$ is well-defined, then $M_\phi$ is the largest number of sign changes of $\phi''-c$ over all levels $c$.
Assumption~\eqref{cond:A} holds
if $\phi$ is differentiable and $[-1,1]$ is the union of finitely many intervals
on each of which $\phi'$ is convex or concave.  In particular, this
holds for piecewise polynomial differentiable functions~$\phi$.
Assumption~\eqref{cond:A} may fail for highly oscillatory kernels
producing infinitely many shocks in a single kick.

\subsection{Main results.}
\label{sec:main-results}
In Lemma~\ref{lem:F} we prove that under~\eqref{cond:A}, the function $\psi=\phi'=\partial_x \phi$ is differentiable  almost everywhere and derive from this that
for every fixed $(n,x)\in\Z\times\R$, the random function 
\[f_n=F'_n=\partial_xF_n\] 
is differentiable at $x$ with probability $1$.  We denote its derivative by \[f'_n=\partial_x f_n=F''_n\] and define
\begin{equation}
  \label{eq:def-q}
q=\Pp\bigl\{f'_0(0)<-2\bigr\}.
\end{equation}
In Lemma~\ref{lem:F} we also prove that $q>0$.

Our first main result is the following: 
\begin{theorem}\label{thm:exp-convergence}
Suppose assumption~\eqref{cond:A} holds.   Fix $v\in\R$. Almost surely, any two one-sided minimizers $\gamma^1,\gamma^2$ of slope $v$ \textup{(}with arbitrary endpoints\textup{)} satisfy
\begin{equation}
  \label{eq:exp-contraction}
\limsup_{k\to-\infty}\frac1{|k|}\ln\bigl|\gamma^1_k-\gamma^2_k\bigr|\le\ln(1-q)<0 .
\end{equation}
\end{theorem}

\bigskip
This theorem easily extends to a statement on the asymptotic behavior of the two-component Hamiltonian/Lagrangian flow along the minimizers. 
First we recall that differentiating the action with respect to $\gamma_k$, we obtain that
minimizers solve the Euler--Lagrange equation
\begin{equation}
  \label{eq:Euler-Lagrange}
  \gamma_{k+1}-\gamma_k=\gamma_{k}-\gamma_{k-1}+f_{k,\omega}(\gamma_k).
\end{equation}  
Denoting $v_i=\gamma_i-\gamma_{i-1}$, we can rewrite this second-order equation as a Lagrangian or Hamiltonian system, 
\begin{equation}
 \label{eq:Lagrangian-system}
  (\gamma_{k+1},v_{k+1})=\flow_{k,\omega}(\gamma_{k},v_{k}),
\end{equation} 
where the random map $\flow_{k,\omega}:\R\times\R\to \R\times\R$ is defined by
\begin{equation}
  \label{eq:Lagrangian-map}
\flow_{k,\omega}(x,u)=\big(x+ u+f_{k,\omega}(x),\, u+f_{k,\omega}(x)\big).
\end{equation}
These maps resemble the standard map. They are always invertible and, if $f_\omega(k,\cdot)$ is differentiable, then the Jacobian of these maps is identically equal to $1$, which means that they are area-preserving. 
Compositions of these maps define a random dynamical system: for any $k,n\in\Z$ satisfying $k<n$, we define
\[
\flow^{k,n}_\omega= \flow_{n-1,\omega}\circ   \flow_{n-2,\omega}\circ \ldots\circ \flow_{k+1,\omega}\circ\flow_{k,\omega}
\]
and
\[\flow^{n,k}_\omega=(\flow^{k,n}_\omega)^{-1}
= \flow_{k,\omega}^{-1}\circ\flow_{k+1,\omega}^{-1}\circ
\ldots
\circ\flow_{n-2,\omega}^{-1}\circ\flow_{n-1,\omega}^{-1},
\] 
and we set $\flow^{n,n}_\omega$ to be the identity map.

The extension of Theorem~\ref{thm:exp-convergence} mentioned above concerns behavior of the maps $\flow^{n,k}$ as $k\to-\infty$ and can be viewed as a partial description of unstable manifolds for the random dynamical system $\flow=(\flow^{n,k}_\omega)$. This can be done in terms of eternal (i.e., defined for all times $n\in\Z$) solutions of the randomly forced Burgers equation. 
We recall that in~\cite{kickb:bakhtin2016}, for each $v\in\R$, one-sided minimizers with asymptotic slope $v$ were used to construct eternal nonanticipating solutions of the randomly kicked Burgers equation~\eqref{eq:Burgers}. One way to do this is through solutions of the associated HJB equation and derivatives of the Busemann functions, and we will revisit this approach in Section~\ref{sec:global-HJB}. However, to state the unstable manifold result, it is more straightforward to recall the interpretation of solutions of the Burgers equation as velocity fields of particles following the minimizing paths. 

We say that a measurable and locally bounded function $u:\R\to\R$ has spatial average $v\in\R$ and write $u\in \HH'(v)$ if 
\[
\lim_{R\to\infty}\frac{1}{R}\int_0^R u(x) dx = \lim_{R\to\infty}\frac{1}{R}\int_{-R}^0 u(x) dx = v.  
\]

The following result is contained in Theorem~3.1, Lemma~9.8 and Theorem~9.10 of~\cite{kickb:bakhtin2016}.
\begin{theorem} 
  \label{thm:global_Burgers_solutions}
  Let $v\in\R$. On an event $\EventGlobalSolution=\EventGlobalSolution_v$ of probability $1$, there is a unique global right-continuous $\HH'(v)$-valued viscosity solution $u^v=u^{v}_{n,\omega}(x)$ of the Burgers equation~\eqref{eq:Burgers}.
It is given by
\begin{equation} \label{eq:def-of-solution}
  u^{v}_{n,\omega}(x)= x - \gamma^{v,n}_{n-1,\omega}(x),\quad (n,x)\in\Z\times\R. 
\end{equation}
For every $n\in\Z$, $u^{v}_{n,\omega}$ is $\Gc_{n-1}$-measurable. The set $\Sc_n$ of discontinuities (shocks) of $u^{v}_{n,\omega}$ is countable. It coincides with the set of discontinuities of $\gamma^{v,n}_{n-1,\omega}(\cdot)$.
\end{theorem}
The right-hand side of formula~\eqref{eq:def-of-solution} is the velocity of the particle traveling without acceleration from its position $\gamma^{v,n}_{n-1,\omega}(x)$ at time $n-1$ to $x$ at time~$n$. 

Now we can state our extension of Theorem~\ref{thm:exp-convergence}. We use $|\cdot|$ to denote the Euclidean norm in $\R^2$.
\begin{theorem}
  \label{thm:exp-convergence-for-2d-system}
  Under the assumptions of Theorem~\ref{thm:exp-convergence}, let $v\in\R$ and $n\in\Z$.
With probability $1$, for every two points, $x,y\in\R$,  
\[
\limsup_{k\to-\infty}\frac{1}{|k|}\ln \big|\flow^{n,k}_\omega(x,u^v_{n,\omega}(x))-\flow^{n,k}_\omega(y,u^v_{n,\omega}(y))\big|\le \ln(1-q)<0.
\]
\end{theorem}  

This theorem means that the  (random) graph  of the global solution  $u^v_{n,\omega}$, \[\Gamma^v_\omega(n)=\Big\{\big(x,u^{v}_{n,\omega}(x)\big):\ x\in\R\Big\}\subset\R^2\] is contained in an unstable manifold of the random Lagrangian flow $\flow$.

\bigskip

Our next goal is to state a version of the same results in terms of linearizations of the Lagrangian flow $\flow$ along one-sided minimizers.
We note first that since the map $x\mapsto \gamma^{v,n}_{k,\omega}(x)$ constructed in part~\ref{it:minimizers-monotone-backw-map} of Theorem~\ref{thm:basics-on-minimizers}
is monotone, Lebesgue's differentiability theorem (see, e.g., \cite[Theorem~3.23]{Folland:MR1681462}) implies that it is differentiable Lebesgue-almost everywhere.
\begin{theorem} 
\label{thm:positive-L-exp-linear}
 Let $v\in\R$ and $n\in\Z$. Then almost surely, for Lebesgue-a.e.~$x\in\R$, the derivatives $\partial_x\gamma^{v,n}_{k,\omega}(x)$ are well-defined and
\begin{equation}
  \label{eq:exp-conv}
\limsup_{k\to-\infty}\, \frac{1}{|k|}\, \ln \partial_x\gamma^{v,n}_{k,\omega}(x)\, \le\, \ln(1-q)<0 .
\end{equation} 
\end{theorem}  
This statement may be interpreted as the claim that the forward Lyapunov exponent of the linearization of the random Lagrangian/Hamiltonian flow \eqref{eq:Lagrangian-system}
is at least $-\ln(1-q)>0$ along almost every one-sided minimizer. 

This is especially easy to see if one makes an extra assumption $\phi\in C^2$. Then, with probability $1$, $F_k\in C^2$ for all $k$, and the Jacobian matrix of the Lagrangian map $S_{k,\omega}(x,u)$ introduced in~\eqref{eq:Lagrangian-map} is well-defined for all $(x,u)$ and equals
\begin{equation}
  \label{eq:Jacobians}
DS_{k}(x,u)=\begin{pmatrix}
  1+f'_{k}(x)&1\\ 
  f'_{k}(x)&1
\end{pmatrix}.
\end{equation}
Theorem~\ref{thm:positive-L-exp-linear} implies that if we take a point $(n,x)$ such that $u_n$ is differentiable at $x$ (i.e., almost every $x$ since $\id-u_n$ is monotone), the backward iterations of the vector $(1,u'_n(x))$ (the tangent to the graph of the solution $u_n$) with matrices defined in~\eqref{eq:Jacobians} decay to zero exponentially with probability~$1$. Thus we obtain the following corollary:

\begin{corollary}
  \label{cor:Lyap-pos}
Suppose $\phi\in C^2$, and let $v\in\R$ and $n\in\Z$. Then, with probability $1$, for almost every $x\in\R$,
\[
\liminf_{k\to-\infty}\frac1{|k|}\ln\bigl\|D\flow^{k,n}_\omega\bigl(\gamma^{v,n}_{k,\omega}(x),\,\gamma^{v,n}_{k,\omega}(x)-\gamma^{v,n}_{k-1,\omega}(x)\bigr)\bigr\|\ge-\ln(1-q)>0,
\]
where $\|\cdot\|$ is the operator norm associated with $|\cdot|$.
\end{corollary}

\medskip Had the one-sided minimizers been typical solutions of the Lagrangian flow, the positivity of the Lyapunov exponent would follow from Furstenberg's theory of Lyapunov exponents, see~\cite{Furstenberg:MR163345} or an exposition, e.g., 
 in~\cite{Bougerol-Lacroix:MR886674}. Assuming 
 $F_k\in C^2(\R)$ a.s., 
 the determinant of the Jacobian in~\eqref{eq:Jacobians}
 identically equals $1$ (so that all these maps are area-preserving). Thus the sum of the associated Lyapunov exponents equals zero. Matrices in~\eqref{eq:Jacobians} 
%
are conjugated to matrices of the form 
\[
Y(a_k,b_k,\lambda)=\begin{pmatrix}a_k-\lambda b_k&-1\\ 1&0\end{pmatrix},
\] 
with $a_k=f'_{k,\omega}(x)$, $b_k\equiv 1$, $\lambda=-2$ by the transformation 
$C=\begin{pmatrix}1&0\\ 1&-1\end{pmatrix}.$ 
In~\cite[Proposition 4.1 of Part B, Chapter II (p. 212)]
{Bougerol-Lacroix:MR886674},
Furstenberg's method is used to derive
that the cocycle generated by products of such i.i.d.\ matrices 
with nondegenerate distribution of $(a_k,b_k)$
has positive Lyapunov exponents (under the usual integrability conditions guaranteeing their finiteness).  Thus so does the linearized cocycle generated by the Jacobian matrices~\eqref{eq:Jacobians}.

\medskip

We stress, however, that 
  one-sided minimizers are not typical solutions 
  of~\eqref{eq:Lagrangian-system}. For a given asymptotic slope $v$ and an endpoint $(n,x)$ the minimizer $\gamma^{v,n}(x)$ is defined through the entire realization of the random potential on $\{\ldots,n-2,n-1\}\times \R$, so the Furstenberg theory is not applicable, and our proof of Theorem~\ref{thm:positive-L-exp-linear} and other results has to rely on other tools that we develop.

 \section{The organization of the paper}

 The general plan of the proof was explained in Section~\ref{sec:results-in-words}. Let us now explain how the proofs are organized.

In Section~\ref{sec:global-HJB}, we recall the necessary background on global solutions of the HJB equation associated with the Burgers equation from~\cite{kickb:bakhtin2016}.

Section~\ref{sec:density-shocks} gives an estimate on the number of shocks in terms of turning points. Assuming an estimate on the density of turning points that will be proved in Section~\ref{sec:density-turning}, we show that the density of shocks of global solutions is finite and derive that there are no eternal shocks.

In Section~\ref{sec:one-kick} we study the behavior of one step of the LO semigroup, at the bare minimum needed for~Section~\ref{sec:exp-convergence}.

In Section~\ref{sec:exp-convergence}, we prove our main result on exponential convergence of minimizers to each other, Theorem~\ref{thm:exp-convergence}. This section relies on the fact that there are no global shocks established in~Section~\ref{sec:density-shocks}. 

In Section~\ref{eq:proof-of-linearized-positive-Lyapunov-exponent}, we use the results of Section~\ref{sec:exp-convergence} to prove Theorem~\ref{thm:positive-L-exp-linear}  on positivity of the Lyapunov exponent of the linearization along the minimizers.

The goal of the next several sections is to prove the estimate on the density of turning points that Section~\ref{sec:density-shocks} relies on. This estimate is proved in Section~\ref{sec:density-turning}. Sections~\ref{sec:turning-basics}--\ref{sec:turning-LO} provide the necessary background.

In Section~\ref{sec:turning-basics}, we prove a collection of basic properties of turning numbers that are routinely used throughout the paper.

In Section~\ref{sec:kicks}, we prove the regularity properties of the kicks $f_n$ that we based our main results on in Section~\ref{sec:main-results}. Importantly, we also estimate the effect of one kick on turning numbers of the solution. These estimates are then used in Section~\ref{sec:density-turning}.

Section~\ref{sec:turning-LO} studies how turning numbers behave under the LO operator. This is then used in Section~\ref{sec:density-turning}. 

Section~\ref{sec:density-turning} proves the estimate on the density of turning points needed for Section~\ref{sec:density-shocks}.
It relies on Section~\ref{sec:turning-LO}, where the effect of the LO operator on turning points is studied, and Section~\ref{sec:kicks}, where an estimate on the density of turning numbers for one kick is given.

\section{Global solutions of the HJB equation }\label{sec:global-HJB}
Here we collect the results on global solutions of the HJB equation~\eqref{eq:Hamilton-Jacobi-forced} from~\cite{kickb:bakhtin2016}. 

First we introduce the Lax--Oleinik (LO) operator, which was more pretentiously called Hamilton--Jacobi--Bellman--Hopf--Lax--Oleinik (HJBHLO) in~\cite{kickb:bakhtin2016}: for a function $V:\R\to\R$, we define 
\begin{equation}
  \label{eq:LO-operator}
\LO V(x)=\inf_{z\in\R}\Bigl[V(z)+\tfrac12(x-z)^2\Bigr],\quad x\in\R,
\end{equation}
whenever this definition results in a finite infimum for all $x\in\R$.

We define the random dynamical system composed of solution operators by the following recursion:
\begin{align*}
\Phi^{k,k}W&=W,\\
\Phi^{k,n}W&=\Phi(\Phi^{k,n-1}W+F_{n-1}),\quad n>k.
\end{align*}

\begin{theorem}[\cite{kickb:bakhtin2016}]\label{thm:B}
Fix $v\in\R$. On the  full probability event $\EventGlobalSolution$ introduced in Theorem~\ref{thm:global_Burgers_solutions}, one can define  functions 
$U_n=U^v_n:\R\to\R$, $n\in\Z$, with the following properties.
\begin{enumerate}[1.]
\item\label{B1}  
For every $n\in\Z$, $U_n$ is locally Lipschitz, and for all $x\in \R\setminus\Sc_n$,
$U'_n(x)=u_n(x)$ where $u_n$ is the global solution of the Burgers equation 
and $\Sc_n$ is the set of its shocks 
given in Theorem~\ref{thm:global_Burgers_solutions}. Moreover, $u_n(x)$ is the right derivative of $U_n(x)$ for all $x\in\R$.
We have
\begin{equation}
  \label{eq:slope-of-U}
\lim_{x\to\pm\infty}\frac{U_n(x)}{x}= v,\quad  n\in\Z,
\end{equation}
and
\begin{equation}
  \label{eq:global-sol-HJB-1step}
U_n(x)=\inf_{z\in\R}\Bigl[U_{n-1}(z)+F_{n-1}(z)+\frac12(x-z)^2\Bigr],\quad (n,x)\in\Z\times\R,
\end{equation}
i.e.,
\begin{equation}
  \label{eq:global-sol-HJB-1stepLO}
U_n=\LO V_{n-1},\quad n\in\Z,
\end{equation}
where
\begin{equation}
  \label{eq:V(n)}
V_n= U_n+F_n
\end{equation}
and the operator $\LO$ is defined in~\eqref{eq:LO-operator}. For the sake of reference, we also rewrite this as
\begin{equation}
  \label{eq:global-sol-HJB-1step-alt}
U_{n+1}(x)=\inf_{z\in\R}\Bigl[V_n(z)+\frac12(x-z)^2\Bigr],\quad (n,x)\in\Z\times\R.
\end{equation}

\item \label{it:minimizers-are-characteristics} For all  $n\in\Z,$ $x\in\R$, the set 
\[
\{\gamma_{n-1}:\ \gamma\ \text{\rm is a one-sided minimizer with endpoint}\ (n,x)\ \text{\rm and slope } v\}
\]
is a subset of the set 
$Z_{n-1}(x)$ of points $z$ providing the infimum on the 
right-hand side of  \eqref{eq:global-sol-HJB-1step}. (In fact, these two sets coincide but we only need this inclusion proved in~\cite{kickb:bakhtin2016}.)
\item\label{B2}  The random function $U_n(\cdot)-U_n(0)$ is $\Gc_{n-1}$-measurable.
\item\label{B3} For every $(m,y)\in\Z\times\R$, with probability $1$, the following holds: \[U_{n,\Theta^{m,y}\omega}(x)-U_{n,\Theta^{m,y}\omega}(0)=U_{n+m,\omega}(x+y)-U_{n+m,\omega}(y),\quad (n,x)\in\Z\times\R.\]

\item\label{B4} For $N\le -1$, we  let $U^N_0:=\Phi^{N,0}W_v$, where  $W_v(x)=vx$, and let $u^N_0$ and $u_0$ be the right derivatives of $U^N_0$ and $U_0$. Almost surely $u^N_0(x)\to u_0(x)$ as $N\to-\infty$ at every continuity point $x$ of $u_0$.
\end{enumerate}
\end{theorem}

\begin{remark}\rm Part~\ref{B1} means that $U_n$ is a global solution (a unique solution of tilt $v$) of our  stochastic  HJB equation, or the LO cocycle generated by the random potential $F$. It also establishes a connection with the global solution of the Burgers equation.
Part~\ref{it:minimizers-are-characteristics} establishes a connection between the global solution $U$ and the foliation of $\Z\times\R$ into one-sided minimizers.
Part~\ref{B2} says that although the global LO solutions are defined up to an additive constant, their increments are determined by the history of the forcing. Part~\ref{B3} states the stationarity of the increments of $U$ ($U$ itself is not stationary). More precisely, this property is skew-invariance under the shifts. Part~\ref{B4} says that the linear initial condition with tilt $v$ is in the basin of pullback attraction of $U_n$. The 1F1S (One Force --- One Solution) Principle in~\cite{kickb:bakhtin2016} provides a description of the basin of attraction.
\end{remark}

\section{Shocks and turning points}

\label{sec:density-shocks}
We say that a function $u$ is cadlag if it is continuous on the right and at every point $x$, the left limit $u(x-)$ is well-defined.

For a solution $u$ of the Burgers equation at some time, its discontinuities or jumps are
often called shocks. 
Our first result is a deterministic statement relating shocks and turning numbers.
For a set $A$, we denote the number of elements in $A$ by $\#A\in\N\cup\{0,\infty\}$. 
\begin{theorem}\label{thm:shocks-turns}
  Let $u$ be a locally bounded cadlag function with no positive jumps. Let  $\Sc$ be its set of shocks. Then for any $L>1$,
  \begin{equation}\label{eq:no_of_shocks}
\#\bigl(\Sc\cap(0,L)\bigr)\le\frac12\,\liminf_{c\to-\infty}T\bigl(u,c,(0,L)\bigr).
\end{equation}
\end{theorem}  
Note that we do not make any assumption on finiteness of either side of~\eqref{eq:no_of_shocks}.
\begin{proof} 
It suffices to prove the following: if $n\in\N$ and points $x_1,x_2,\ldots,x_n$ are distinct shocks of $u$ on $(0,L)$, then
for all sufficiently negative $c$,
\begin{equation}
  \label{eq:T-bigger-2n}
T\bigl(u,c,(0,L)\bigr)\ge 2n.
\end{equation}
Let  $x_1<\ldots<x_n$ and let $B=\sup_{x\in(0,L)}|u(x)|<\infty$.

Let $d>0$ be the smallest distance between distinct elements of the set $\{0,x_1,\ldots,x_n,L\}$. We claim that~\eqref{eq:T-bigger-2n} holds for all
\begin{equation}
  \label{eq: c large negative}
  c<-\frac{4B}{d}.
\end{equation}   
 Let $\delta=\min_i\{u(x_i-)-u(x_i)\}>0$, and choose $s>0$ 
 small enough to ensure that $s<d/4$, $|c|s<\delta/2$,
 and
 $u(x_i)-u(x_i-s)\le - \delta/2 $ for all $i$.
Let $y_i=x_i-s$ for all $i=1,\ldots,n$. Let us also define $x_0=s$ and $y_{n+1}=L-s$.
Then 
\[x_0<y_1<x_1<y_2<\ldots<x_{n-1}<y_n<x_n<y_{n+1}.\]
Moreover, $y_{i+1}-x_i>d/2$ for all $i=0,\ldots,n$.

Let $f=u-c\id=u+|c|\id$. For $i=1,\ldots,n$, we  have 
\[
f(x_i)-f(y_i)=u(x_i)-u(x_i-s)+|c|s\le -\frac{\delta}{2}+|c|s<0,
\]
and for $i=0,\ldots,n$, we have, due to \eqref{eq: c large negative},
\begin{align*}
f(y_{i+1})-f(x_i)&=u(y_{i+1})-u(x_i)+|c|(y_{i+1}-x_i)
\\ &> -2B+\frac{4B}{d}\cdot \frac{d}{2}=0. 
\end{align*}
Thus $f$ has $2n+1$ increments with alternating signs, and \eqref{eq:T-bigger-2n} follows.
\end{proof}  

\bigskip
For a random function $h=h_\omega$ on an interval $I$ and a level $c\in\R$, we define
\begin{equation} 
  \label{eq:ave-turning-def}
\Tm(h,c,I):=\E T\bigl(h,c,I\bigr)\in[0,\infty].
\end{equation}

In Sections~\ref{sec:turning-basics}--\ref{sec:density-turning} we will prove the following important result:
\begin{lemma}\label{lem:bound-on-Tm} Let $v\in\R$. Let $u=u^v_\omega$ be the global solution of the Burgers equation constructed in Theorem~\ref{thm:global_Burgers_solutions}.
For all $c\in\R$ and $L>1$,
\[
\Tm\bigl(u_0,c,(0,L)\bigr)\le\frac{M_\phi}{q}\,L,
\]
where $M_\phi$ is introduced in Assumption~\eqref{cond:A} and $q$ is defined in~\eqref{eq:def-q}.
\end{lemma}

From this lemma we can derive an estimate on the mean number of shocks of the solution. 
We denote the set of shocks of $u_n=u_{n,\omega}$ by $\Sc_n=\Sc_{n,\omega}$.
\begin{theorem}\label{thm:ave-shock-density} For all $v\in\R$,  $n\in\Z$, and $L>1$, 
  \[
  \E \#(\Sc_n\cap[0,L))\le \frac{M_\phi}{2q}L. 
  \] 
In particular, almost surely, the shock set $\Sc_n$, $n\in\Z$, is locally finite. 
\end{theorem}  
\begin{proof} Using~Theorem~\ref{thm:shocks-turns}, Fatou's lemma, and 
Lemma~\ref{lem:bound-on-Tm}, we obtain
\begin{align*}
\E \#\bigl(\Sc_0\cap(0,L)\bigr)\le &\frac12 \E\liminf_{c\to-\infty}T\bigl(u_0,c,(0,L)\bigr)
\\
\le & \frac12 \liminf_{c\to-\infty} \Tm\bigl(u_0,c,(0,L)\bigr)
\\
\le & \frac{1}{2}\cdot \frac{M_\phi}{q}L. 
\end{align*}
Due to stationarity, this estimate also  holds for arbitrary $n$ in place of $0$ and any open interval of length $L$ in place of $(0,L)$.  This also implies the same estimate for an interval with one or two ends included since that interval may be covered by open intervals with lengths arbitrarily close to $L$, and the proof is complete. 
\end{proof}

Let us recall the notions of successors and predecessors from \cite{kickb:bakhtin2016}. 
We'll write
$\gamma^-(n,x)$ and $\gamma^+(n,x)$ for the leftmost and rightmost minimizers with endpoint $(n,x)$ described in Theorem~\ref{thm:basics-on-minimizers}.

If $m\le n$ and shocks $y\in\Sc_m$ and $x\in\Sc_{n}$
satisfy $\gamma^-_m(n,x)\le y \le \gamma^+_m(n,x)$,
then we say that $(n,x)$ absorbs $(m,y)$.
In that case, $(n,x)$ is called a  successor of $(m,y)$, and $(m,y)$ is called a predecessor of $(n,x)$. Absorption is transitive due to monotonicity of the maps $\gamma^\pm$.

The following result is a consequence of Lemma~8.3 of \cite{kickb:bakhtin2016} and an inductive argument based on the transitivity of absorption.

\begin{lemma}
  \label{lem:successor}
If $m<n$ and $y\in\Sc_m$, then $(m,y)$ has a unique successor $(n,x)$ at time $n$.
\end{lemma}

A shock $x\in\Sc_n$ is called global or eternal if, for every $m<n$, there is a predecessor of $(n,x)$ in $\Sc_m$. 
The set of all global shocks at time $n$ is denoted by $\Ec_n\subset \Sc_n$.

\begin{lemma}\label{lem:eternal-predecessors} If $\sigma\in\Ec_n$, then at least one of the predecessors of $\sigma$ at time $n-1$ is also eternal.
\end{lemma}
\begin{proof} There is a finite interval containing all the predecessors of $\sigma$ in $\Sc_{n-1}$. Theorem~\ref{thm:ave-shock-density} implies there are finitely many of them. For each $m<n$, there is a predecessor of $\sigma$ in $\Sc_m$. This predecessor has a successor in $\Sc_{n-1}$ which has to be one of these finitely many shocks. Therefore, one of them has predecessors at infinitely many, hence at all, times $m<n$.
\end{proof}    

\begin{theorem}\label{thm:no global shocks}
  With probability $1$, $\Ec_n=\emptyset$ for all $n$.
\end{theorem}

\begin{proof}
The distribution of $\Ec_n$ does not depend on $n$ and is invariant under spatial shifts.
Let $\rho=\E\#(\Ec_0\cap[0,1))$. Since $\Ec_0\subset\Sc_0$, Theorem~\ref{thm:ave-shock-density} implies $\rho\le M_\phi/(2q)<\infty$.

For a shock $\sigma\in \Sc_0$, its successor in $\Sc_1$ is uniquely defined by Lemma~\ref{lem:successor}. We denote it by $\tau(\sigma)$. Note that $\tau$ maps $\Sc_0$ into $\Sc_1$, $\Ec_0$ onto $\Ec_1$, and commutes with spatial shifts. 

Since $\Pp$ is invariant under spatial shifts, we have
\begin{align*}
\rho=\E\,\#(\Ec_0\cap[0,1))&=\sum_{j\in\Z}\E\,\#\{\sigma\in\Ec_0\cap[0,1):\ \tau(\sigma)\in[j,j+1)\}\\
&=\sum_{j\in\Z}\E\,\#\{\sigma\in\Ec_0\cap[-j,-j+1):\ \tau(\sigma)\in[0,1)\}\\
&=\E\,\#\{\sigma\in\Ec_0:\ \tau(\sigma)\in[0,1)\}
\\
&=\E\sum_{\sigma'\in\Ec_1\cap[0,1)}\#\bigl(\tau^{-1}(\sigma')\cap \Ec_0\bigr).
\end{align*}
By Lemma~\ref{lem:eternal-predecessors}, each term in the last sum is at least $1$, and $\E \#\bigl(\Ec_1\cap[0,1)\bigr)=\rho<\infty$. Hence no point of $\Ec_1\cap[0,1)$ has two preimages. Shift invariance now implies that 
\begin{equation}
  \label{eq:merge-with-prob0}
\Pp\Big\{\exists \sigma_1,\sigma_2\in\Ec_0:\ \sigma_1\ne\sigma_2,\ \tau(\sigma_1)=\tau(\sigma_2)\Big\}=0.
\end{equation}  
In other words, with probability $1$, eternal shocks do not merge.
Let us now show that if eternal shocks exist (i.e., if $\rho>0$), they have to merge at times. This contradiction will show that no eternal shocks exist.

First, following \cite[p.~31]{kickb:bakhtin2016},
for any integer $r\in\N$, we define
\begin{multline*}
  A_r=\big\{ \exists x,y\in[-r,r]:\ x<y,\quad -r<\gamma^+_{-1}(0,x)<
  \gamma^-_{-1}(0,y)<r\big\}
\end{multline*}  
and 
\begin{multline*}
B_r:=\big\{F_0(w)=0\ \text{for all }w\in[-r,r],\ \\
 \ F_0(r+1)<-3(r+1)^2,\ \ F_0(-r-1)<-3(r+1)^2\big\}.
\end{multline*}

The following statements were proved on the same page of~\cite{kickb:bakhtin2016} but were not given any number:
\begin{lemma}\label{eq:creating-merge}
  \begin{enumerate}[(a)]
    \item \label{it:B_r} $\Pp(B_r)>0$ and $B_r$ is independent of $\Gc_{-1}$.
    \item\label{it:merge} 
    Let $r\in\N$. 
    On $A_r\cap B_r$, there is no point $z$ such that $\gamma^\pm_0(1,z)\in(x,y)$, where $x,y$ are the points from the definition of $A_r$. In particular,
    all shocks in $\Sc_0$ between $x$ and $y$
    have the same successor $(1,z^*)$ defined by
    $z^*=\inf\{z:\gamma_0^+(1,z)\ge y\}$.
  \end{enumerate}
\end{lemma}  

The idea of the proof of part~\eqref{it:merge} is to show that a candidate path passing between $x$ and $y$ at time $0$ cannot be optimal: replacing the value of the path at time $0$ by $r+1$ or $-r-1$, where the potential is very negative, we would obtain a path with smaller action.  

We will use this lemma to show that our assumption $\rho>0$ contradicts~\eqref{eq:merge-with-prob0}.

\medskip

We claim that there is $r_0$ such that the event $C=\{\#(\Ec_0\cap(-r_0,r_0))\ge2\}$ has positive probability. Otherwise, we would have $\#\Ec_0\le 1$ almost surely and that would imply
\[
1\ge \E \#\Ec_0 =\sum_{j\in\Z} \E \# (\Ec_0\cap[j,j+1))=\sum_{j\in\Z}\rho,  
\]  
contradicting $\rho>0$.

Now let $r(\omega)$ be the smallest integer $r\ge r_0$ such that
\[
-r<\gamma^+_{-1}(0,-r_0)<\gamma^-_{-1}(0,r_0)<r.
\] 
Note that $\{r(\omega)=r\}\subset A_r$ for every $r\in\N$: the role of $x$ and $y$ in the definition of
$A_r$ is played by $-r_0$ and $r_0$.

Since $\Pp(C)>0$, there is $r\in\N$ such that $\Pp(C\cap\{r(\omega)=r\})>0$. Let  $D=C\cap\{r(\omega)=r\}\cap B_r$.
This event has positive probability since 
$\Pp(D)=\Pp(C\cap\{r(\omega)=r\})\Pp(B_r)>0$ due to part~\eqref{it:B_r} of Lemma~\ref{eq:creating-merge} and the fact that $C$ and $\{r(\omega)=r\}$ are $\Gc_{-1}$-measurable.

On the other hand, $D\subset A_r\cap B_r$, so part~\eqref{it:merge} of Lemma~\ref{eq:creating-merge} implies that all shocks between $-r_0$ and $r_0$ merge, and there are at least two merging shocks since $D\subset C$.  This contradicts~\eqref{eq:merge-with-prob0}  and implies $\rho=0$, which in turn implies $\Ec_0=\emptyset$ almost surely, and the same holds for every time $n\in\Z$ in place of $0$.
\end{proof}

\section{One kick}\label{sec:one-kick}
In this section we study the effect of one kick. We work deterministically. We let $V=U+F$, where
$F$ is a realization of the kick,  $U$ represents the state just before the kick and $V$ just after the kick. We need the following assumption:

\begin{itemize}
\item[\cond{H}{cond:H}] $z\mapsto U(z)-\frac12z^2$ is concave; $F\in C^1(\R)$; and there is $c\ge 0$ with $V(z)\ge-c(1+|z|)$ for all $z$.
\end{itemize}
The condition on $U$ is a  semiconcavity condition with a linear modulus and semiconcavity constant $1$, see \cite[Definition 1.1.1 and Proposition 1.1.3]{CannarsaSinestrari_HJB}. 
We recall the LO operator $\LO$ introduced in~\eqref{eq:LO-operator}. 

Let $Z(x)$ be the set of $z$ at which the infimum in~\eqref{eq:LO-operator} is attained.

\begin{lemma}\label{lem:M}
Assume \eqref{cond:H}.
\begin{enumerate}[(i)]
\item \label{it:basics-on-M} For every $x\in\R$, $Z(x)$ is nonempty and compact. For every $R>0$, there is $\rho_R$ such that  $|x|\le R$ implies $ Z(x)\subset[-\rho_R,\rho_R]$.
\item \label{it:UVdifferentiable}If $z\in Z(x)$, then $U$ and $V$ are differentiable at $z$ and $V'(z)=x-z$.
\item \label{it:monotonicity-M}  If $x<x'$, $z\in Z(x)$, $z'\in Z(x')$, then $z<z'$.
\item \label{it:closed-graph} If $x_i\to x$, $z_i\in Z(x_i)$ and $z_i\to z$, then $z\in Z(x)$. 
\item \label{it:M-structure} The function $x\mapsto Z^*(x)=\max Z(x)$ is strictly increasing and right-continuous, and its left limit at $x$ is $Z_*(x)=\min Z(x)$. If $Z(x)=\{z\}$, $x_i\to x$ and $z_i\in Z(x_i)$, then $z_i\to z$.
\item \label{it:semiconcavity-LO}
$x\mapsto \LO V(x)-\frac12x^2$ is concave, and $\LO V(x)\ge-c'(1+|x|)$ with $c'=c+c^2/2$. The right and left derivatives of $\LO V$ at $x$ are $x-Z^*(x)$ and $x-Z_*(x)$. In particular $\LO V$ is differentiable at $x$ if and only if $Z(x)$ is a single point.
\end{enumerate}
\end{lemma}

\begin{proof}
\eqref{it:basics-on-M}. Let $R>0$. If $|x|\le R$, then 
\[V(z)+\frac12(x-z)^2\ge-c(1+|z|)+\frac12(|z|-R)_+^2.\] The claim follows since  this tends to $+\infty$ as $|z|\to\infty$ uniformly in $|x|\le R$, and the l.h.s.\ at $z=0$ is at most $V(0)+\frac12R^2$.

\eqref{it:UVdifferentiable}. Since $z\in Z(x)$, for all $h\in\R$ we have 
\[V(z+h)+\tfrac12(x-(z+h))^2\ge V(z)+\tfrac12(x-z)^2,\]
i.e.,
\[V(z+h)\ge V(z)+(x-z)h-\frac12 h^2.\]
 Since $F$ is differentiable at $z$, this gives 
 \[U(z+h)\ge U(z)+(x-z-F'(z))h+o(h),\quad  h\to0.\]
For $g(y)=U(y)-\frac12y^2$ 
and  $s_0=x-2z-F'(z)$, this implies
\[
g(z+h)\ge g(z)+s_0h-o(h).
\]
Combining this with concavity of $g$ due to~\eqref{cond:H}, we obtain that $s_0=g'(z)$. Therefore, 
$U'(z)=s_0+z=x-z-F'(z)$, and $V'(z)=x-z$. (This is really the statement that a semiconcave function with a nonempty subdifferential at a point is differentiable there, \cite[Propositions 3.1.5 and 3.3.4]{CannarsaSinestrari_HJB}.)

\eqref{it:monotonicity-M}. Adding
\begin{align*}
  V(z')+\tfrac12(x-z')^2&\ge V(z)+\tfrac12(x-z)^2\\
  V(z)+\tfrac12(x'-z)^2&\ge V(z')+\tfrac12(x'-z')^2,
\end{align*} 
we obtain $(x-x')(z-z')\ge 0$. To exclude $z=z'$, we apply~\eqref{it:UVdifferentiable} to see that in that case we would have $x-z=V'(z)=x'-z$, which is a contradiction.

\eqref{it:closed-graph}. $\LO V$ is continuous, as an infimum over the compact set $[-\rho_R,\rho_R]$ of functions equicontinuous in $x$ on $[-R,R]$. It remains to take the limit in $V(z_i)+\frac12(x_i-z_i)^2=\LO V(x_i)$.

\eqref{it:M-structure}. Strict monotonicity follows from~\eqref{it:monotonicity-M}.  
If $x_i\downarrow x$, then (due to~\eqref{it:monotonicity-M}) the points $Z^*(x_i)$ decrease to a limit $z\ge Z^*(x)$  and $z\in Z(x)$ by~\eqref{it:closed-graph}. Therefore, $z=Z^*(x)$. 
If $x_i\uparrow x$, then the points $Z^*(x_i)$ increase to a limit $z\le Z_*(x)$, and $z\in Z(x)$. Thus $z=Z_*(x)$. The last statement follows from \eqref{it:basics-on-M}  and \eqref{it:closed-graph}: $(z_i)$ is bounded and all its limit points lie in $Z(x)$.

\eqref{it:semiconcavity-LO}. The function 
\[\chi(x)=\LO V(x)-\frac12x^2=\min_z\Big[V(z)+\frac12z^2-xz\Big]\]
 is a minimum of affine functions of $x$, hence concave. The lower bound:
 \begin{align*}
 V(z)+\frac12(x-z)^2&\ge-c(1+|x|)-c|z-x|+\frac12(z-x)^2
 \\
 & \ge-c(1+|x|)-\frac12c^2 \\
 & \ge  -(c+\frac12c^2)(1+|x|). 
 \end{align*}
 
 Let $z^+=Z^*(x)$, $h>0$, and $z_h\in Z(x+h)$. 
 Then 
 \[
 \chi(x+h)=V(z_h)+\frac12z_h^2-(x+h)z_h\ge\chi(x)-hz_h
 \]
  and \[\chi(x+h)\le V(z^+)+\frac12 (z^+)^2-(x+h)z^+=\chi(x)-hz^+.\]
  Thus
\[
-z_h\le\frac{\chi(x+h)-\chi(x)}h\le-z^+
\]
and $z_h\to z^+$ as $h\downarrow0$ by~\eqref{it:M-structure}. Hence the right derivative of $\chi$ at $x$ is $-Z^*(x)$. Similarly, the left derivative is $-Z_*(x)$, and our claims follow.

\end{proof}

\section{Exponential convergence of one-sided minimizers}
\label{sec:exp-convergence}
The main goal of this section is to prove our main result on exponential convergence of minimizers to each other, Theorem~\ref{thm:exp-convergence}. As a consequence, we also derive the exponential convergence of the $2$-component Lagrangian flow stated in Theorem~\ref{thm:exp-convergence-for-2d-system}.

Throughout this section, we fix $v\in\R$ and work with one-sided minimizers of slope $v$ and global solutions $U=U^v$ of tilt~$v$ and their derivatives $u=u^v$ averaging to $v$.

\subsection{Proof of Theorem~\ref{thm:exp-convergence} }

\begin{lemma} \label{lem:HJB solutions semiconcave} 
On $\EventGlobalSolution$  (the event of full probability on which  Theorems~\ref{thm:global_Burgers_solutions} and \ref{thm:B} hold), functions $U_n,F_n$, and 
\[V_n=U_n+F_n\] satisfy condition~\eqref{cond:H} 
of Section~\ref{sec:one-kick} for every $n$. 
\end{lemma} 
\begin{proof} To prove the concavity of $U_n(x)-x^2/2$, it suffices to use~\eqref{eq:global-sol-HJB-1step}
to represent it as an infimum of affine functions of $x$: 
\[U_n(x)-\frac12x^2=\inf_z\Big[V_{n-1}(z)+\frac12z^2-xz\Big].\] 
The remaining conditions on $F$ and $V$ follow directly from Lemma~\ref{lem:F}(b), \eqref{eq:F-sublinear},
and~\eqref{eq:slope-of-U} of Theorem~\ref{thm:B}.
\end{proof}

Recalling Theorem~\ref{thm:B}\eqref{it:minimizers-are-characteristics}, 
we denote by $Z_n(x)=Z_{n,\omega}(x)$ the set of points providing the minimum in \eqref{eq:global-sol-HJB-1step-alt} and
$K_n=K_{n,\omega}=\bigcup_x Z_{n,\omega}(x)$. Then Lemma~\ref{lem:M} applies to $Z=Z_n$, $\LO V_n=U_{n+1}$ for all $n$. In particular, the right derivative $u_n$ of $U_n$ exists. 

From now on we work on the smaller event of full probability on which all shock sets $\Sc_n$ are locally finite (Theorem~\ref{thm:ave-shock-density}).

\begin{lemma}\label{lem:1sided-minimizers}
Let $\gamma$ be a one-sided minimizer (with asymptotic slope $v$) ending at $(n,x)$. Then for every
$k<n$ the following holds:
\begin{enumerate}[(a)]
\item  $\gamma_k\in K_k$, 
\item $V_k$ and $U_k$ are differentiable at $\gamma_k$ and 
\begin{equation}
  \label{eq:ode-minimizers}
\gamma_{k+1}=\gamma_k+V_k'(\gamma_k),
\end{equation}
\item  $\gamma_k\notin\Sc_k$, that is, $Z_{k-1}(\gamma_k)=\{\gamma_{k-1}\}$.
\end{enumerate}
\end{lemma}
\begin{proof}  Due to~Theorem~\ref{thm:B}\eqref{it:minimizers-are-characteristics}, we have $\gamma_k\in Z_k(\gamma_{k+1})
\subset K_k$.  The differentiability of $V_k$ at $\gamma_k$ and equation~\eqref{eq:ode-minimizers} follow from Lemma~\ref{lem:M}\eqref{it:UVdifferentiable}. Thus, since $F_k$ is differentiable at $\gamma_k$, so is $U_k$. Applying Lemma~\ref{lem:M}\eqref{it:semiconcavity-LO} to $U_k=\Phi V_{k-1}$, we obtain the remaining claim.
\end{proof}

\begin{lemma}\label{lem:kill} If $n\in\Z$, $\omega\in\EventGlobalSolution$, 
  $z\in K_{n,\omega}\setminus\Nc_{n,\omega}$,
  then $f'_n(z)\ge-2$.
\end{lemma}

\begin{proof} We recall that for a function $f$, its second difference at a point $z\in\R$ is the function
\[
  h\mapsto f(z+h)+f(z-h)-2f(z)=(f(z+h)-f(z))-(f(z)-f(z-h)).
\]
Let 
\[
W(y)=V_n(y)+\frac12y^2.
\]
Since $z\in K_n$, there is $x\in\R$ such that $z\in Z_n(x)$.
The function $y\mapsto W(y)-xy$ has a minimum at $y=z$. Thus, its second difference 
at $z$ is nonnegative and so is the second difference of $W$ at~$z$.
Let us represent
\[
W(y)
= \Big(U_n(y)-\frac12y^2\Big)+y^2+F_n(y).
\]
Since the first term on the right is concave due to Lemma~\ref{lem:HJB solutions semiconcave}, its second difference is nonpositive. The second difference of $y^2$ is $2h^2$,
and the second difference of $F_n$ at $z\notin\Nc_n$ is $f'_n(z)h^2+o(h^2)$ due to part \eqref{it:reg-of-F}  of
Lemma~\ref{lem:F}.

 Hence $0\le(2+f'_n(z))h^2+o(h^2)$, and our claim follows.
\end{proof}

For a Borel set $B$, and times $k,n\in\Z$ with $k<n$, let $\gamma_k(n,B)$ denote 
 the set of points $z\in\R$ such that $z=\gamma_k$ for some one-sided minimizer $\gamma$ ending at 
 a point $(n,x)$ with $x\in B$.

We denote $\Pp\{0\in\gamma_k(0,\R)\}=a_k$. By stationarity, $\Pp\{z\in\gamma_k(0,\R)\}=a_k$ for all $z\in\R$.

\begin{lemma}\label{lem:density-survivors}
For all $k<0$, we have $a_k\le(1-q)^{|k|}$. 
\end{lemma}

\begin{proof} 

We define $z_{k}=0$ and then recursively $z_{i+1}=z_{i}+V'_i(z_i)$ as long as $z_i\in K_i$.
Let $D_i$ be the event that $z_i$ is defined and belongs to $K_i$. On $\bigcap_{i<j}D_i$ the point $z_j$ is defined, and it is $\Gc_{j-1}$-measurable, since $V_i$ is determined by $\Gc_i$ up to an additive constant. We set $z_j=0$ outside this event.
By Lemma~\ref{lem:1sided-minimizers},
\[ 
\{0\in\gamma_k(0,\R)\} \subset \bigcap_{i=k}^{-1}D_i.
\]
 Let $D'_i=\{z_i\notin \Nc_i,\ f'_i(z_i)<-2\}^c$. Then, by Lemma~\ref{lem:kill}, 
 \[
 D_i\subset\{z_i\in\Nc_i\}\cup\{f'_i(z_i)\ge-2\}= D'_i.
 \]
 Since $\bigcap_{i<j}D_i\in\Gc_{j-1}$, we can compute using Lemma~\ref{lem:F}\eqref{lem:density-of-Nc}:
\[
\Pp\Bigl(\bigcap_{i\le j}D_i\Bigr)\le\E\Bigl[\ONE_{\bigcap_{i<j}D_i}\,\Pp(D'_j\,\big|\,\Gc_{j-1})\Bigr]=(1-q)\,\Pp\Bigl(\bigcap_{i<j}D_i\Bigr).
\]
Iterating this relation, we complete the proof.
\end{proof}

\begin{lemma}\label{lem:nonabsorb} For all $k<0$, we have $\E |\gamma_k(0,[0,1))|=a_k$. 
\end{lemma}  
\begin{proof}
Using stationarity and the Fubini theorem, we obtain 
\begin{align*}
\E |\gamma_k(0,[0,1))|&=\sum_{j\in\Z} \E|\gamma_k(0,[0,1))\cap[j,j+1)|
\\ &= \sum_{j\in\Z} \E |\gamma_k(0,[-j,-j+1))\cap[0,1)|
\\& =\E |\gamma_k(0,\R)\cap[0,1)|
\\ &= \int_0^1\Pp\{z\in\gamma_k(0,\R)\}dz= a_k.
\end{align*}
\end{proof}  

\begin{lemma}\label{lem:bc}
Almost surely, for all $n,j\in\Z$ and every $c<-\ln(1-q)$, there is $k_0$ such that
$|\gamma_k(n,[j,j+1))|\le e^{-c(n-k)}$ for all $k< k_0$.
\end{lemma}
\begin{proof}
It suffices to prove the claim for fixed $n$, $j$ and $c$: there are countably many
pairs $(n,j)$, and the claim for a sequence $c_i\uparrow-\ln(1-q)$ implies it
for all $c$. By stationarity, we may take $n=0$ and $j=0$.
Using Lemmas~\ref{lem:density-survivors} and \ref{lem:nonabsorb}, and Markov's inequality, we obtain 
\[\sum_{m\in\N}\Pp\big\{|\gamma_{-m}(0,[0,1))|>e^{-cm}\big\}\le\sum_{m\in\N}e^{cm
}(1-q)^m<\infty,\]
and our claim follows from the Borel--Cantelli lemma. 
\end{proof}

\begin{lemma}\label{lem:contractions-if-no-shocks} 
  With probability $1$, the following holds true: if $n\in\Z$, $x,y\in\R$, $x<y$, and there is $k_0<n$ such that $\Sc_k\cap [\gamma_k(n,x-),\gamma_k(n,y)] =\emptyset$ for all $k\le k_0$, then 
  \begin{equation}\label{eq:intervals-shrink}
\limsup_{k\to-\infty}\frac{1}{|k|}\ln(\gamma_k(n,y)-\gamma_k(n,x-))\le \ln(1-q).
  \end{equation}  

\end{lemma}
\begin{proof} 
Let 
\begin{equation}
  \label{eq:interval-in-past}
B_k(n,x,y)=[\gamma_k(n,x-),\gamma_k(n,y)],\quad x<y,\ k<n.
\end{equation}
Since $\{k\}\times B_k(n,x,y)$ contains no shocks for $k\le k_0$, we have 
\[\gamma_k(n,y)-\gamma_k(n,x-)=|B_k(n,x,y)|=|\gamma_k(k_0,B_{k_0}(n,x,y))|,\quad k<k_0.\] 
Thus, covering $\{k_0\}\times B_{k_0}$ by finitely many intervals of the form $\{k_0\}\times [j,j+1)$ 
and applying Lemma~\ref{lem:bc} on each of them (we use stationarity here), we obtain~\eqref{eq:intervals-shrink}.
\end{proof}  

\bpf[Proof of Theorem~\ref{thm:exp-convergence}] 
We work on the event of full probability on which the shock sets are locally finite at all times (Theorem~\ref{thm:ave-shock-density}), there are no global shocks (Theorem~\ref{thm:no global shocks}), and the exponential contraction~\eqref{eq:intervals-shrink} for pairs of minimizers such that shocks between them exist at most at finitely many times holds (Lemma~\ref{lem:contractions-if-no-shocks}).

Restricting any two one-sided minimizers to a common one-sided infinite time interval, we see that it suffices to show that~\eqref{eq:exp-contraction} holds a.s.\ for pairs of one-sided minimizers ending at the same time $n$. Moreover, it suffices to consider only integer $x,y$ and minimizers $\gamma_k(n,x-)$ and $\gamma_k(n,y)$ as in Lemma~\ref{lem:contractions-if-no-shocks} because all the other minimizers ending at time $n$ are squeezed between a pair of such minimizers.

Furthermore, it suffices to show that the finiteness condition on shocks squeezed between pairs of minimizers guaranteeing~\eqref{eq:intervals-shrink} holds for all $n,x,y$. 
Suppose that, on the contrary,  there is $n\in\Z$, points $x,y\in\R$  satisfying $x<y$, and a sequence $k_m\downarrow-\infty$
such that there is a shock $\sigma_{k_m}\in B_{k_m}(n,x,y)$ (see \eqref{eq:interval-in-past}) at each time $k_m$, $m\in\N$.

Each of the shocks $\sigma_{k_m}$ has a successor at time $n$ and it has to belong to $\{n\}\times[x,y]$ by monotonicity. Since there are only finitely many shocks in this interval,  there is at least one of them that is a successor to infinitely many shocks $\sigma_{k_m}$, i.e., a global shock. This contradicts the definition of our full probability event and  completes the proof.
\epf

\subsection{Proof of Theorem \ref{thm:exp-convergence-for-2d-system}}
The phase space trajectories   $\flow^{n,k}_\omega(x,u^v_\omega(n,x))$
follow minimizers and their velocities/increments. Thus we have
\begin{align*}
&\flow^{n,k}_\omega(x,u^v_\omega(n,x))-\flow^{n,k}_\omega(y,u^v_\omega(n,y))
\\
=&
(\gamma^{v,n}_{k,\omega}(x),\gamma^{v,n}_{k,\omega}(x)-\gamma^{v,n}_{k-1,\omega}(x))- (\gamma^{v,n}_{k,\omega}(y),\gamma^{v,n}_{k,\omega}(y)-\gamma^{v,n}_{k-1,\omega}(y))
\\
=&(\gamma^{v,n}_{k,\omega}(x)-\gamma^{v,n}_{k,\omega}(y),\gamma^{v,n}_{k,\omega}(x)-\gamma^{v,n}_{k,\omega}(y)-(\gamma^{v,n}_{k-1,\omega}(x)-\gamma^{v,n}_{k-1,\omega}(y))),
\end{align*}
and the result follows from Theorem~\ref{thm:exp-convergence}.

\section{Hyperbolicity of the linearization along minimizers}
\label{eq:proof-of-linearized-positive-Lyapunov-exponent}

The goal of this section is to prove Theorem~\ref{thm:positive-L-exp-linear}.
It suffices to prove~\eqref{eq:exp-conv} for $n=0$. So  we fix any $v\in\R$ and $n=0$ and throughout this section use $\gamma_{k,\omega}(x)=\gamma^{v,n}_{k,\omega}(x)$ for brevity.

For a monotone function $\psi$ we define $D(\psi)$ to be the full measure set on which the derivative $\psi'$ of $\psi$ is well-defined.

\begin{lemma}\label{lem:image}
Let $\psi:\R\to\R$ be nondecreasing and right continuous. Then 
\begin{equation}\label{eq:image}
\bigl|\psi((0,1))\bigr|=\psi(1-)-\psi(0)-\sum_{x\in \Sc_\psi\cap(0,1)}\bigl(\psi(x)-\psi(x-)\bigr),
\end{equation}
where $\Sc_\psi$ is the countable set of discontinuities of $\psi$, 
and
\begin{equation}\label{eq:monotone}
\int_0^1\psi' dx\ \le\ \bigl|\psi((0,1))\bigr|. 
\end{equation}
\end{lemma}

\bpf 
Up to a countable set, \[\psi((0,1))=(\psi(0),\psi(1-))\setminus\bigcup_{x\in\mathcal S_\psi\cap(0,1)}[\psi(x-),\psi(x)),\] the removed intervals being disjoint. This implies~\eqref{eq:image}.

Let $\nu$ be the Borel measure defined by $\nu((a,b])=\psi(b)-\psi(a)$ for all intervals $(a,b]\subset(0,1)$. 
 Let's decompose $\nu(dx)=f(x)dx+\nu_s(dx)$ into the absolutely continuous part with density $f$ and the singular part.

  By the  differentiation theorem for regular Borel measures (see, e.g., Theorem 3.22 in \cite{Folland:MR1681462}),
  
$f=\psi'$ a.e.
Since the countable set $\Sc_\psi$ has zero Lebesgue measure,
\[
\begin{aligned}
\int_0^1\psi'(x)dx&=\int_{(0,1)}f(x)dx=\int_{(0,1)\setminus \Sc_\psi}f(x)dx\\&\le\ \nu((0,1)\setminus \Sc_\psi)=\bigl|\psi((0,1))\bigr|\ \le\ \bigl|\psi([0,1])\bigr|,
\end{aligned}
\]
completing the proof.
\epf

\medskip

The following is a direct corollary of~Lemmas~\ref{lem:image} and~\ref{lem:nonabsorb}.

\begin{lemma} 
  \label{lem:integral-estimate-on-derivative}
  \begin{equation}
    \E \int_{[0,1]\cap D(\gamma_{k,\omega})}\gamma'_{k,\omega}(x)\, dx\le a_k,\quad k<0.
  \end{equation}  
\end{lemma}  

\medskip

Now we can derive Theorem~\ref{thm:positive-L-exp-linear}. 
 For any numbers $c_1,c_2$ satisfying 
$0<c_1<c_2<-\ln(1-q)$,
Lemma~\ref{lem:integral-estimate-on-derivative} and the Markov inequality imply
\[
\sum_{k<0}\Pp\Bigg\{\int_{[0,1]\cap D(\gamma_{k,\omega})}\gamma'_{k,\omega}(x) dx>e^{-c_2|k|}\Bigg\}\le 
\sum_{k<0}e^{c_2|k|}a_k<\infty,
\]
so, with probability $1$, we have that if $|k|$ is sufficiently large, then
\[
\int_{[0,1]\cap D(\gamma_{k,\omega})}\gamma'_{k,\omega}(x)\,dx\le e^{-c_2|k|}.
\]
For those $k$, the Markov inequality for Lebesgue measure gives
\[
\bigg|\Big\{x\in[0,1]\cap D(\gamma_{k,\omega}):\gamma'_{k,\omega}(x)\ge 
e^{-c_1 |k|}\Big\}\bigg|\le e^{c_1|k|-c_2|k|}.
\]
Since this is summable in $k<0$ and $|\R\setminus D(\gamma_{k,\omega})|=0$, the Borel--Cantelli lemma implies that for almost every $x\in[0,1]$, and sufficiently large $|k|$,  $\gamma'_{k,\omega}(x)$ is well-defined and  bounded by 
$e^{-c_1 |k|}$. Letting $c_1\to -\ln(1-q)$, we obtain~\eqref{eq:exp-conv} for almost every $x\in[0,1]$. By
stationarity, the same holds on $[j,j+1]$ for every $j\in\Z$, which
completes the proof.

\section{Turning numbers}
\label{sec:turning-basics}
\subsection{Elementary properties}
We will use the notation  introduced in Section~\ref{sec:assumption-A}.
\begin{lemma} \label{lem:turning}
\begin{enumerate}[(a)]
  \item \label{it:Sm-zero} $\Sm(a)=0$ iff all nonzero elements of $a$ are of the same sign. 
  \item \label{it:Sm-subseq} If $a'$ is a subsequence of $a$, then $\Sm(a')\le \Sm (a)$.
  \item \label{it:splitting-element} If $a'$ is obtained from $a$ by replacing a term $b$ by two consecutive terms $b_1,b_2$ with $b_1+b_2=b$, then $\Sm(a)\le\Sm(a')$.
  \item \label{it:extending-mesh} If $X,X'$ are finite subsets of $I$ satisfying $X\subset X'$, then $\Sm(\Delta_{X}h)\le\Sm(\Delta_{X'}h)$.
  \item \label{it:concatenate} If $a$ is the concatenation of $a^1,\dots,a^p$, then \[\sum_i\Sm(a^i)\le\Sm(a)\le\sum_i\Sm(a^i)+p-1.\]
  \item  \label{it:T-for-monotone} $T(h,I)=0$ iff $h$ is monotone on $I$. 
  \item \label{it:monotone-transform-value} For any strictly monotone map $\alpha:\R\to\R$,
   $T(\alpha\circ h, I)=T(h, I)$.
  \item \label{it:monotone-transform-argument}
  If $\alpha$ is a strictly monotone map of an interval $J$ onto $I$, then
  $T(h\circ\alpha,J)=T(h,I)$.
  \item \label{it:T-union} If $J_1,J_2\subset I$ are intervals with $\sup J_1\le\inf J_2$, then \[T(h,J_1)+T(h,J_2)\le T(h,I).\]
  \item \label{it:T-inclusion} If $I\subset J$, then $T(h,I)\le T(h,J)$.   

\item \label{it:approx-by-mesh}
If $I$ is open, $h$ is right-continuous, $D\subset I$ is dense in $I$, and $h_n:I\to\R$ are functions with $h_n(x)\to h(x)$ for all $x\in D$, then $T(h,I)\le\liminf_nT(h_n,I)$.  

\item \label{it:approx-by-mesh-2} In the setting of part~\eqref{it:approx-by-mesh},  the supremum in the definition of $T(h,I)$ may be restricted to finite sets $X\subset D$. In particular, if $I=(0,L)$,  $\delta_m=L2^{-m}$,
\begin{equation}\label{eq:dyadic-mesh}
X_{\delta_m}=\{\delta_m,2\delta_m,\ldots, L-\delta_m\}, 
\end{equation}
and 
\begin{equation}
  \label{eq:Sm_delta}
\Sm_{\delta_m}(h)=\Sm(\Delta_{X_{\delta_m}}h),
\end{equation}
then 
\[
\Sm_{\delta_m}(h)\nearrow T(h,I), \quad m\to\infty.
\]

\item \label{it:structure} If $T(h,I)=N<\infty$, then there are points $p_1\le \dots \le p_N$ 
in the closure of $I$ 
such that
$h$ is monotone on each component of $I\setminus\{p_1,\dots,p_N\}$.
\item\label{it:differentiable-if-finite-turning} If $T(h,I)<\infty$, then the set $\Nc_h(I)\subset I$ of points of $I$ where $h$ is not differentiable has Lebesgue measure zero.
\item \label{it:continuity} If $h=\phi'$ for some function $\phi$ and $T(h,I)<\infty$, then $h$ is continuous on~$I$.
  \item \label{eq:lower-semic-T}
For every $h$, the function $c\mapsto T(h,c,I)$ is lower semicontinuous. 
\end{enumerate}
\end{lemma}  

\bpf Parts~\eqref{it:Sm-zero} and \eqref{it:Sm-subseq} are obvious. 
To prove part~\eqref{it:splitting-element}, we notice that if $b=0$, then $a$ without $b$ is a subsequence of $a'$, and if $b\ne0$, then one of $b_1,b_2$ has the same sign as $b$, so the sequence of signs of $a$ is a subsequence of that of $a'$. 

To prove~\eqref{it:extending-mesh}, it suffices to consider the case where $X'$ is obtained by adding one point $x'$ to $X$. If $x'$ is between two consecutive points of $X$, then the desired claim follows from part~\eqref{it:splitting-element}. If $x'$ is smaller or larger than all points of $X$, then 
the claim follows from  part~\eqref{it:Sm-subseq}.

To prove~\eqref{it:concatenate}, we note that the sign changes of $a$ contain all sign changes of all $a^i$, $i=1,\ldots,p$, and each transition from $a^i$ to $a^{i+1}$, $i=1,\ldots,p-1,$ may also contribute a sign change.

Part~\eqref{it:T-for-monotone} follows from part~\eqref{it:Sm-zero}.

Part~\eqref{it:monotone-transform-value} follows from the fact that $\Sm(\Delta_X(\alpha\circ h))=\Sm(\Delta_Xh)$.

Part~\eqref{it:monotone-transform-argument} follows from the identity $\Sm(\Delta_X (h\circ\alpha))=\Sm(\Delta_{\alpha(X)} h)$ valid for all finite $X\subset J$. 

To prove part~\eqref{it:T-union}, it suffices to apply the first inequality of part~\eqref{it:concatenate} to $\Delta_{X_1}h$ and $\Delta_{X_2}h$ for $X_1\subset J_1$ and $X_2\subset J_2$. 

Part~\eqref{it:T-inclusion} is a specific case of part~\eqref{it:T-union}.

To prove~\eqref{it:approx-by-mesh}, for an arbitrary finite $X\subset I$, we can use 
right-continuity of $h$ and density of $D$ to find $x_i'\in D$, $x_i\le x_i'$, close enough to $x_i$ to ensure that $x'_0<\dots<x'_r$ and every nonzero increment of $h$ along $X$ has the same sign as the corresponding increment along $X'=\{x'_i\}$. For large $n$ the nonzero increments of $h$ along $X'$ have the same signs as those of $h_n$. For those $n$, we have $\Sm(\Delta_{X}h)\le\Sm(\Delta_{X'}h)\le \Sm(\Delta_{X'}h_n)\le T(h_n,I)$. 
Taking $\liminf$ of both sides, we obtain $\Sm(\Delta_{X}h)\le \liminf_{n\to\infty}T(h_n,I)$. Now taking $\sup$ of both sides we obtain the desired inequality. 

The first claim of part~\eqref{it:approx-by-mesh-2} follows from the inequality $\Sm(\Delta_{X}h)\le\Sm(\Delta_{X'}h)$ with $X'\subset D$ obtained in the proof of part~\eqref{it:approx-by-mesh}. For the second claim, let $D=\bigcup_m X_{\delta_m}$. Since $X_{\delta_m}\subset X_{\delta_{m+1}}$ and every finite subset of $D$ is contained in some $X_{\delta_m}$, part~\eqref{it:extending-mesh} implies that $\Sm_{\delta_m}(h)$ is nondecreasing in $m$ and converges to the supremum over finite $X\subset D$.

Let us prove~\eqref{it:structure}. We define $F(x)=T(h,I\cap (-\infty,x])$,  $x\in\R$. This is a nondecreasing function with values in $\{0,1,\ldots,N\}$. Let $p_i=\inf\{x:F(x)\ge i\}$, $i=1,\ldots,N$. Clearly, $p_1\le p_2\le \ldots\le p_N$. 

We call a vector $(a_1,a_2,a_3)$ a nonmonotonicity triple for $h$ if $a_1<a_2<a_3$ and $\Sm(\Delta_{\{a_1,a_2,a_3\}}h)=1$, i.e., the signs of $h(a_2)-h(a_1)$ and $h(a_3)-h(a_2)$ are different.
We have $p_1>-\infty$, since otherwise for every $x$, there would exist a nonmonotonicity triple on the left of $x$, i.e., points $a_1<a_2<a_3<x$ such that the signs of $h(a_2)-h(a_1)$ and $h(a_3)-h(a_2)$ are different. Thus there would be infinitely many such triples on disjoint intervals, and this would contradict the finiteness of $N$.   Also, there cannot be any nonmonotonicity triple $(a_1,a_2,a_3)$
between $p_i$ and $p_{i+1}$ because otherwise, taking $X\subset I\cap (-\infty, a_1)$ such that 
$\Sm(\Delta_X h)\ge i$, we obtain that $\Sm(\Delta_{X\cup\{a_1,a_2,a_3\}} h)\ge i+1$ contradicting the definition of $p_{i+1}$.

Part~\eqref{it:differentiable-if-finite-turning} follows from~\eqref{it:structure} and the fact that monotone functions are a.e.-differentiable, see, e.g.,~\cite[Theorem 3.23]{Folland:MR1681462}.

To prove \eqref{it:continuity}, we first recall that the Darboux theorem implies that $h$ has the intermediate value property. 
Let us use part \eqref{it:structure} to find intervals of monotonicity of $h$. On each of them $h$ is continuous because it is monotone and makes no jumps due to the intermediate value property. Now take a point $p$ separating two monotonicity intervals.  By the mean value theorem,
\[
\frac{\phi(x)-\phi(p)}{x-p}=h(\xi(x))
\]  
for some $\xi(x)\in(p,x)$. As $x\searrow p$, the l.h.s.\ converges to $h(p)$ and the r.h.s.\ converges to $h(p+)$ by monotonicity of $h$ in the right neighborhood of $p$. The same argument shows that $h(p-)=h(p)$.

To prove~\eqref{eq:lower-semic-T}, let $X=\{x_0<\dots<x_r\}\subset I$. If $c_n\to c$, then every nonzero increment of $h-c\id$ along $X$ has the same sign as the corresponding increment of $h-c_n\id$ for large $n$, so by \eqref{it:Sm-subseq}, 
\[\Sm(\Delta_{X}(h-c\id))\le\Sm(\Delta_{X}(h-c_n\id))\le T(h,c_n,I)\] for large $n$. Taking $\liminf_{n\to\infty}$ of both sides, we obtain 
\[
\Sm(\Delta_{X}(h-c\id))\le \liminf_{n\to\infty} T(h,c_n,I),
\]
and taking $\sup_X$ of both sides, we obtain  $T(h,c,I)\le \liminf_{n\to\infty} T(h,c_n,I)$, the desired lower semicontinuity property.
\epf

\section{Random kicks under assumption~\eqref{cond:A}}
\label{sec:kicks}
\subsection{Regularity of random kicks under assumption~\eqref{cond:A}}
Let $\psi=\phi'$. It is a continuous odd function vanishing outside $(-1,1)$.  Part~\eqref{it:differentiable-if-finite-turning} of Lemma~\ref{lem:turning} implies that  
the set $\Nc_\psi$ of points at which $\psi$ is not differentiable has zero Lebesgue measure.
For $n\in\Z$ and $\omega\in\Omega$, we define
\begin{equation}
  \label{eq:Nc_n}
\Nc_{n,\omega}=\Bigl\{x\in\R:\ \frac{x-\eta}{\kappa}\in\Nc_\psi\ \text{\ for some\ }(n,\eta,\xi,\kappa)\in\omega\Bigr\},
\end{equation}
and for $n\in\Z$, $\omega\in\Omega$, \ $x\in\R\setminus\Nc_{n,\omega}$, we define
\[
f'_{n,\omega}(x)=F''_{n,\omega}(x)=\sum_{(n,\eta,\xi,\kappa)\in\omega}\frac{\xi}{\kappa^2}\,\psi'\Bigl(\frac{x-\eta}{\kappa}\Bigr).
\]

We recall that  for $n\in\Z$,  $\Gc_n$ is the $\sigma$-algebra generated by the history of the Poisson process up to time~$n$.

\begin{lemma}\label{lem:F}
\begin{enumerate}[(a)]
\item \label{it:T-of-g}
For every $(n,\eta,\xi,\kappa)$ and every $c\in\R$ the function $g(x)=\frac\xi\kappa\psi\bigl(\frac{x-\eta}\kappa\bigr)$ satisfies $T(g,c,\R)\le M_\phi$.
\item \label{it:reg-of-F} For every $n\in\Z$  and $\omega\in\Omega$, the following holds:
\begin{enumerate}[i)]
  \item
$F_{n,\omega}\in C^1(\R)$;
\item 
 $\Nc_{n,\omega}$ is a Lebesgue null set; 
\item  \label{it:computing-second-derivative}
at every $x\in\R\setminus\Nc_{n,\omega}$ the function $f_{n,\omega}$ is differentiable with derivative $f'_{n,\omega}(x)$.
\end{enumerate}
\item \label{it:q-positive}Let 
\begin{equation}
  \label{eq:def-q2}
q=\Pp\bigl\{0\notin\Nc_{0,\omega},\ f'_{0,\omega}(0)<-2\bigr\}
\end{equation}
(this is a more precise definition of $q$ than~\eqref{eq:def-q}). Then $q>0$.

\item\label{lem:density-of-Nc}
$\Pp\{y\in\Nc_{n,\omega}\}=0$ for every $y\in\R$. If $Y$ is a $\Gc_{n-1}$-measurable real random variable, then $\Pp\{Y\in\Nc_{n,\omega}\}=0$ and
\begin{equation}
  \label{eq:very-neg-F''-cond-on-past}
\Pp\Bigl(Y\notin\Nc_{n,\omega},\ f'_{n,\omega}(Y)<-2\,\big|\,\Gc_{n-1}\Bigr)=q\qquad\text{a.s.}
\end{equation}
\end{enumerate}
\end{lemma}
\begin{proof}
Part \eqref{it:T-of-g}. If $\xi=0$, then $T(g,c,\R)=0$. If $\xi\ne0$, then 
$g-c\id$ is a monotone transform of $\psi-c\id$, and our claim follows from parts \eqref{it:monotone-transform-value} and~\eqref{it:monotone-transform-argument} of Lemma~\ref{lem:turning}.

Part~\eqref{it:reg-of-F}. For every bounded open interval $I$, for every $\omega\in\Omega$, there are finitely many Poisson points contributing to the summation in~\eqref{eq:shot-noise-definition} for $x\in I$. Thus,
on $I$, $F_{n,\omega}$  is a sum of finitely many $C^1$ functions,
$I\cap \Nc_{n,\omega}$ is a finite union of Lebesgue null sets, and
  on $I\setminus \Nc_{n,\omega}$ their first and second derivatives are well-defined, so our claim follows.

Part~\eqref{it:q-positive}. First, we claim that there is a number $c>0$ and a set of positive Lebesgue measure on which $\phi''$ is well defined and smaller than $-c$. The opposite would mean that $\phi''=\psi'\ge 0$ a.e., and then for all $c<0$, the function $\psi-c\id$ has derivative greater than $|c|>0$ and is piecewise monotone. Hence it is nondecreasing. Letting $c\nearrow 0$, we obtain that $\psi$ is nondecreasing. This can only happen if $\psi\equiv0$ and $\phi\equiv 0$, so our claim holds.

Also, there is a number~$c'>0$ such that $\xi>c'$ with positive probability. It is easy to construct
a positive probability event on which there are $N>2/(cc')$ Poisson points each contributing a number smaller than $-cc'$ to $f'_{0,\omega}(0)$, so that $f'_{0,\omega}(0)<-Ncc'<-2$ with positive probability. 

Part~\eqref{lem:density-of-Nc}.
For $y\in\R$ we define \[A_n(y)=\{\omega:\ y\in\Nc_{n,\omega}\},\quad B_n(y)=\bigl\{\omega:\ y\notin\Nc_{n,\omega},\ f'_{n,\omega}(y)<-2\bigr\}.\]

Due to the translational invariance of the Poisson process, $\Pp(A_n(y))=p$ does not depend on $n$ or $y$.
Part~\eqref{it:reg-of-F} and the Fubini--Tonelli theorem imply that 
\[
0 =\E \Leb([0,1]\cap \Nc_{n,\omega}) =\int_{[0,1]} \Pp(A_n(y))dy=p.
\] 
Also, $\Pp(B_n(y))=q$  (with $q$  defined in~\eqref{eq:def-q2}) does not depend on $n$ or~$y$.

\smallskip

Let $\omega_n=\omega|_{\{n\}\times\R\times\R\times\R}$. The set $\Nc_{n,\omega}$ and the function $f'_{n,\omega}$ are determined by $\omega_n$. 
We will need  $\{0,1\}$-valued functions $H_A,H_B$ such that $\ONE_{A_n(y)}=H_A(y,\omega_n)$ and $\ONE_{B_n(y)}=H_B(y,\omega_n)$ for all $n$ and $y$. 

For an arbitrary $\{0,1\}$-valued measurable function $H=H(y,\omega_n)$, we can define $p(y)=\E H(y,\omega_n)$. Since $\omega_n$ is independent of $\Gc_{n-1}$, we obtain
\begin{equation}\label{eq:freeze}
\E\bigl[H(Y,\omega_n)\,\big|\,\Gc_{n-1}\bigr]=p(Y)\qquad\text{a.s.}
\end{equation}
This is a version of a standard probability result but we provide a proof below for completeness.
For $H=H_A$, we have $p(y)\equiv 0$, and \eqref{eq:freeze}  implies $\Pp(Y\in\Nc_n\,|\,\Gc_{n-1})=0$ a.s. Taking expectations, we obtain $\Pp\{Y\in\Nc_n\}=0$. For $H=H_B$, we have $p(y)\equiv q$, and  \eqref{eq:freeze} implies \eqref{eq:very-neg-F''-cond-on-past}.

It remains to prove~\eqref{eq:freeze}. We can do this directly checking the definition of conditional expectation. First of all, $p(Y)$ is $\Gc_{n-1}$-measurable. Now let $C\in\Gc_{n-1}$, let $\mu$ be the joint distribution of $(Y,\ONE_C)$, and let $\lambda$ be the distribution of $\omega_n$. Since $(Y,\ONE_C)$ is $\Gc_{n-1}$-measurable, it is independent of~$\omega_n$, so the joint distribution of $((Y,\ONE_C),\omega_n)$ is $\mu\times\lambda$, and by the Fubini--Tonelli theorem \cite[Theorem 2.37]{Folland:MR1681462},
\begin{align*}
\E\bigl[H(Y,\omega_n)\ONE_C\bigr]&=
\iint H(y,w)\sigma\mu(dy,d\sigma)\lambda(dw) 
\\&=\int p(y)\sigma\mu(dy,d\sigma)=\E\bigl[p(Y)\ONE_C\bigr].
\end{align*}
 Since $C\in\Gc_{n-1}$ is arbitrary, this concludes the proof of \eqref{eq:freeze}.
\end{proof}

\subsection{Average turning numbers for random kicks}
\label{sec:ave-turning-numbers-for-kick}

For  a stationary random continuous function  $f:\R\to\R$, we define
\begin{equation}
  \label{eq:M-for-turning-pts}
M(f)=\sup\bigg\{\frac{\Tm(f,c,(0,L))}{L}:\ c\in\R,\ L>1\bigg\}.
\end{equation}

The main goal of this section is to prove the following lemma:
\begin{lemma}\label{lem:shot-kicks} $M(f_0)\le M_\phi$, where $M_\phi$ was defined in \eqref{eq:M_phi}.
\end{lemma}

For the proof, we fix $L>1$, $I=(0,L)$, and $I'=(-1,L+1)$. We define 
$X_\delta=\{x_1,\dots,x_{n-1}\}$, where  $n>L$, $\delta=L/n\le1$ and $x_i=i\delta$.
For a function~$f$, we define
\begin{equation}\label{eq:diff}
\Delta^-_\delta f(x)=f(x)-f(x-\delta),\qquad\Delta^+_\delta f(x)=f(x+\delta)-f(x),
\end{equation}
and
\[
D^-_\delta f(x) =\frac{\Delta^-_\delta f(x)}{\delta}=\frac{f(x)-f(x-\delta)}{\delta}.
\]

First, we state several simple facts that we will use more than once.
\begin{lemma}\label{lem:estimate-on-Sm} 
  Let $u$ and $f$ be two deterministic functions, and let $c\in\R$. For a function $g$ on $I$, we write $\Sm_\delta(g,c)=\Sm(\Delta_{X_\delta}(g-c\id))$. For $i=2,\ldots,n-1$, we define 
\begin{align*}
a_i&=\Delta^-_\delta (u-c\id)(x_i)=\Delta^-_\delta u(x_i)-c\delta,
\\
d_i&=\Delta^-_\delta(u+f-c\id)(x_i)=a_i+\Delta^-_\delta f(x_i).
\end{align*}
For $i=2,\ldots,n-2$ and $r\in\R$, we define
\begin{align*}
e_i&=a_{i+1}+\Delta^-_\delta f(x_i),
\\
\alpha_i(r)&=\ONE\big\{(a_i+r\delta)(a_{i+1}+r\delta)<0\big\}.
\end{align*}
\begin{enumerate}[(a)]
\item \label{it:triangle}
If $d_i$  and $e_i$ are nonzero for all $i$, then
\begin{equation}\label{eq:triangle}
\Sm_\delta\bigl(u+f,c\bigr)\le\sum_{i=2}^{n-2}\ONE\{d_ie_i<0\}+\sum_{i=2}^{n-2}\ONE\{e_id_{i+1}<0\}.
\end{equation}
\item \label{it:d_i_e_i_alpha_i} For all $i=2,\ldots,n-2$,
\begin{equation}
  \label{eq:d_i_e_i_alpha_i}
\ONE\{d_ie_i<0\}=\alpha_i\bigl(D^-_\delta f(x_i)\bigr).
\end{equation}
\item \label{it:sum_alpha} For all $r\in\R$,
\begin{equation}\label{eq:sum_alpha}
\sum_{i=2}^{n-2}\alpha_i(r)\le\Sm_\delta(u,c-r).
\end{equation}
\end{enumerate}

\end{lemma}  
\begin{proof}
  $\Sm_\delta\bigl(u+f,c\bigr)$ is the number of indices $i$ with $d_id_{i+1}<0$. If 
$d_id_{i+1}<0$, then  $d_ie_i<0$ or $e_id_{i+1}<0$, and~\eqref{eq:triangle} follows. The identity~\eqref{eq:d_i_e_i_alpha_i} follows directly from the definitions. Rewriting the definition of $\alpha_i(r)$ as 
\[
\alpha_i(r)=\ONE\big\{\Delta^-_\delta\big(u-(c-r)\id\big)(x_i)\cdot\Delta^-_\delta\big(u-(c-r)\id\big)(x_{i+1})<0\big\},
\]
we obtain~\eqref{eq:sum_alpha}.
\end{proof}

The next lemma tracks how the contribution of one Poissonian point uniformly distributed on $I'$ to $f_0$ influences $\E \Sm_\delta$.

\begin{lemma}\label{lem:elementary-kick-turning}
 Let $h:I\to\R$ and let $\gamma:\R\to\R$ be a continuous function that vanishes outside $(-1,1)$, and let $M>0$ be such that $T(\gamma,c,\R)\le M$ for all $c$. Then for almost every $c\in\R$,
\begin{multline}\label{eq:grid}
\frac{1}{L+2}\int_{I'}\Sm_\delta\bigl(h+\gamma(\cdot-\eta),c\bigr)\,d\eta
\\ \le \frac{L}{L+2}M + \frac{L-\delta}{L+2}\Sm_\delta(h,c)+\frac{1}{L+2}\int_{-1}^{1+\delta}\Sm_\delta\bigl(h,c-D^-_\delta\gamma(s)\bigr)\,ds.
\end{multline}
\end{lemma}

\bpf Fix $c$ and $\eta$. Let us define $a_i,d_i,e_i,\alpha_i$ as prescribed by Lemma~\ref{lem:estimate-on-Sm} with $u=h$ and $f=\gamma(\cdot-\eta)$. 
For every $\eta$, all $d_i$  and $e_i$ are nonzero except for finitely many $c$. By the Fubini theorem, for almost every $c$ they are all nonzero for almost every $\eta$. Fix such a value of~$c$, and let $\eta$ be such that they are all nonzero.
We obtain then
\begin{equation*}
\Sm_\delta\bigl(h+\gamma(\cdot-\eta),c\bigr)\le\sum_{i=2}^{n-2}\ONE\{d_ie_i<0\}+\sum_{i=2}^{n-2}\ONE\{e_id_{i+1}<0\}.
\end{equation*}
Since this relation holds for almost every $\eta$, we may integrate it over $\eta\in I'$. It remains to prove that
\begin{align}
\int_{I'}\sum_{i=2}^{n-2}\ONE\{d_ie_i<0\}\,d\eta&\le (L-\delta)\,\Sm_\delta(h,c)+\int_{-1}^{1+\delta}\Sm_\delta\bigl(h,c-D^-_\delta\gamma(s)\bigr)\,ds ,\label{eq:first}\\
\int_{I'}\sum_{i=2}^{n-2}\ONE\{e_id_{i+1}<0\}\,d\eta&\le M L.\label{eq:second}
\end{align}

Proof of~\eqref{eq:first}. 
Lemma \ref{lem:estimate-on-Sm}\eqref{it:d_i_e_i_alpha_i} implies that
for every $i$, by the definitions of $d_i$ and $e_i$,
\[
\ONE\{d_ie_i<0\}=\alpha_i\bigl(D^-_\delta\gamma(x_i-\eta)\bigr).
\]
We integrate this over $\eta$ using the substitution $s=x_i-\eta$. The function $D^-_\delta\gamma$ vanishes outside $(-1,1+\delta)$. Since $\delta<x_i<L$, the interval $x_i-I'=(x_i-L-1,\,x_i+1)$ has length $L+2$ and contains $[-1,1+\delta]$.  So
\begin{align*}
\int_{I'}\alpha_i\bigl(D^-_\delta\gamma(x_i-\eta)\bigr)d\eta&=\int_{x_i-I'}\alpha_i\bigl(D^-_\delta\gamma(s)\bigr)ds
\\&=(L-\delta)\,\alpha_i(0)+\int_{-1}^{1+\delta}\alpha_i\bigl(D^-_\delta\gamma(s)\bigr)ds.
\end{align*}
Therefore,
\begin{equation}
  \label{eq:sum_over_i}
\int_{I'}\sum_{i=2}^{n-2}\ONE\{d_ie_i<0\}\,d\eta=(L-\delta)\sum_{i=2}^{n-2}\alpha_i(0)+\int_{-1}^{1+\delta}\,\sum_{i=2}^{n-2}\alpha_i\bigl(D^-_\delta\gamma(s)\bigr)ds .
\end{equation}
Applying Lemma~\ref{lem:estimate-on-Sm} \eqref{it:sum_alpha} to the r.h.s., we obtain~\eqref{eq:first}.  

 Proof of \eqref{eq:second}.  Fix $i$ and define $\beta=\gamma+(a_{i+1}/\delta)\id$. Letting $s=x_i-\eta$, 
 we obtain
\[
e_i=\Delta^-_\delta\beta(s),\qquad d_{i+1}=\Delta^+_\delta\beta(s).
\]
Substituting $s=x_i-\eta$, we see that 
\begin{equation}
  \label{eq:integal-ed}
\int_{I'}\ONE\{e_id_{i+1}<0\}\,d\eta\le\int_\R\ONE\bigl\{\Delta^-_\delta\beta(s)\,\Delta^+_\delta\beta(s)<0\bigr\}\,ds=\int_0^\delta N(t)\,dt,
\end{equation}
where $N(t)$ is the number of $k\in\Z$ such that $\Delta^-_\delta\beta(t+k\delta)$ and $\Delta^+_\delta\beta(t+k\delta)$ have opposite signs. These are consecutive increments of $\beta$ along the infinite mesh $t+\delta\Z$. Hence $N(t)\le\Sm(\Delta_{X}\beta)$ for a sufficiently long finite piece $X$ of this mesh, and
\[
N(t)\le T(\beta,\R)=T\bigl(\gamma,-a_{i+1}/\delta,\R\bigr)\le M.
\]
So the integral in~\eqref{eq:integal-ed} is at most $\delta M$. The sum over $n-3$ values of $i$ is at most $(n-3)\delta M\le M L$, so \eqref{eq:second} follows. The proof is complete.
\epf

\medskip 

\begin{proof}[Proof of Lemma~\ref{lem:shot-kicks}]
We need to show that for all $c\in\R$ and all $L>1$,
\begin{equation}\label{eq:shot}
\Tm\bigl(f_0,c,(0,L)\bigr)\le M_\phi L.
\end{equation}

Let us fix $L>1$ and $I=(0,L)$. It suffices to  prove that for every $m$ such that $2^m>L$  and  almost every $c\in\R$  
\begin{equation}\label{eq:shotgrid}
\E\,\Sm_{\delta}\bigl(f_0,c\bigr)\le M_\phi L,
\end{equation}
where $\delta=\delta_m=L2^{-m}$ and the sign changes are computed along the dyadic mesh $X_{\delta_m}$ defined in~\eqref{eq:dyadic-mesh}.  In fact, suppose~\eqref{eq:shotgrid} is established for almost all $c\in\R$. Lemma~\ref{lem:turning}\eqref{it:approx-by-mesh-2} implies that 
\[
\Sm_{\delta_m}\bigl(f_0,c\bigr)\nearrow T(f_0,c,I),\quad m\to\infty. 
\]
Then, by monotone convergence, \eqref{eq:shot} holds for those $c\in\R$. Choosing converging sequences of such values of $c$, using Lemma~\ref{lem:turning}\eqref{eq:lower-semic-T} and Fatou's lemma, we can extend~\eqref{eq:shot} to all $c$.

The restriction of $f_0$ to $I$ is determined by the Poisson points with footprint in $\{0\}\times I'$, where $I'=(-1,L+1)$. To prove \eqref{eq:shotgrid}, we will track contributions from these Poisson points 
sequentially.

The number $\nu$ of Poisson points with 
footprint in $\{0\}\times I'$ has Poisson distribution with mean $|I'|=L+2$. Given $\nu$, they are  distributed as 
 $(0,\eta_i,\xi_i,\kappa_i)$, $i=1,\ldots,\nu$,
 where  $(\eta_i,\xi_i,\kappa_i)_{i\in\N}$ is an i.i.d.\ sequence, independent of $\nu$, with 
independent components, $\eta_i$ being uniform on $I'$ and $\xi_i$ and $\kappa_i$ having distributions $P_\xi$ and $P_\kappa$, respectively.

Let's define $h_0=0$ and, for $i\ge1$,
\[
\gamma_i(x)=\frac{\xi_i}{\kappa_i}\,\psi\Bigl(\frac{x}{\kappa_i}\Bigr),\qquad h_i=\sum_{l=1}^i\gamma_l(\cdot-\eta_l).
\]
Thus
\begin{equation}\label{eq:hnu}
f_0=h_\nu\quad\text{on }I .
\end{equation}
We also define $\Psi_i(c)=\E\Sm_\delta(h_i,c)$.
We claim that for every $i\ge1$ and almost every $c$,
\begin{equation}\label{eq:Phi_i_c}
\Psi_i(c)\le \frac{L}{L+2}M_\phi+\frac{L-\delta}{L+2}\Psi_{i-1}(c)+\frac{1}{L+2}\E\int_{-1}^{1+\delta}\Psi_{i-1}\bigl(c-D^-_\delta\gamma_i(s)\bigr)\,ds.
\end{equation}

To estimate $\Psi_i(c)=\E\Sm_\delta(h_i,c)$, first we 
condition on $h_{i-1}$ and $(\xi_i,\kappa_i)$, which are independent of $\eta_i$. 
Then $T(\gamma_i,c,\R)\le M_\phi$ for all $c$ by Lemma~\ref{lem:F}\eqref{it:T-of-g}, and $h_i=h_{i-1}+\gamma_i(\cdot-\eta_i)$. We apply Lemma~\ref{lem:elementary-kick-turning} to $h_{i-1}$ and $\gamma_i$, with $M=M_\phi$. Since $\eta_i$ is uniform on $I'$, the 
l.h.s.\ of~\eqref{eq:grid} equals
$\E\bigl[\Sm_\delta(h_i,c)\,\big|\,h_{i-1},\xi_i,\kappa_i\bigr]$. So, for every $c$ outside a Lebesgue null set $C(h_{i-1},\xi_i,\kappa_i)$,
\begin{multline*}
\E\bigl[\Sm_\delta(h_i,c)\,\big|\,h_{i-1},\xi_i,\kappa_i\bigr]\\ \le \frac{L}{L+2}M_\phi+\frac{L-\delta}{L+2}\Sm_\delta(h_{i-1},c)+\frac{1}{L+2}\int_{-1}^{1+\delta}\Sm_\delta\bigl(h_{i-1},c-D^-_\delta\gamma_i(s)\bigr)\,ds.
\end{multline*}
By the Fubini theorem, the event $\{c\notin C(h_{i-1},\xi_i,\kappa_i)\}$ has probability~$1$  for almost every $c$. For such $c$, taking the expectation of the last display over this event, 
 we obtain~\eqref{eq:Phi_i_c}.

Next, we  claim that for every $i\ge0$ and almost every $c$,
\begin{equation}\label{eq:Phi_i}
\Psi_i(c)\le K i,
\end{equation}
where
\[
K=\frac{L}{L+2}M_\phi.
\]
For $i=0$, $\Psi_0(c)=0$ for all $c$, so \eqref{eq:Phi_i} holds trivially.

Let $i\ge1$ and let $C_{i-1}$ be the null set of levels $c$ at which \eqref{eq:Phi_i} fails for $i-1$. For every fixed $s$ and $\gamma_i$, the set of $c$ such that $c-D^-_\delta\gamma_i(s)\in C_{i-1}$ is a translate of $C_{i-1}$, hence a null set. By Fubini's theorem, for $c$ outside a Lebesgue null set $C'_{i-1}$, we almost surely have $c-D^-_\delta\gamma_i(s)\notin C_{i-1}$ for almost every $s\in(-1,1+\delta)$.  
Let $C_i=C_{i-1}\cup C'_{i-1}$. This is a Lebesgue null set, and for $c\notin C_i$,
the last two terms of \eqref{eq:Phi_i_c} are at most
\[
\frac{L-\delta}{L+2} K (i-1)+\frac{2+\delta}{L+2}K(i-1)=K(i-1),
\]
so \eqref{eq:Phi_i_c} implies 
\[\Psi_i(c)\le K+K(i-1)=Ki,\]
completing the induction step.

\medskip
Finally,
\begin{align*}
 \E \Sm_\delta(f_0,c)&=\sum_{i=0}^\infty \Pp\{\nu=i\}\Psi_i(c)
 \le K\sum_{i=0}^\infty i\Pp\{\nu=i\}
 = K \E \nu = M_\phi L,
\end{align*}
completing the proof of~\eqref{eq:shotgrid} and of the entire lemma.
\end{proof}

\subsection{Changes in turning numbers under a kick}
In this section we use the notation from Section~\ref{sec:ave-turning-numbers-for-kick}.

\begin{lemma}\label{lem:add-kick-turning}
 Let $f:\R\to\R$ be a stationary random continuous function,
\[
w_\delta=w_\delta(f)=D^-_\delta f(0)=\frac{f(0)-f(-\delta)}{\delta}. 
\]
Let $u$ be a random function independent of $f$, and let $\tilde u = u+f$.  Then for all $L>1$, all integers $n> L$, and  all $c\in\R$ outside a countable set,
\begin{equation}\label{eq:stat}
\E \Sm_{\delta}(\tilde u,c)\le M(f) L+\E\Sm_{\delta}(u,c-w_\delta),
\end{equation}
where $\delta=L/n$.
\end{lemma}

\begin{proof}
Let us define $a_i,d_i,e_i,\alpha_i$ as in Lemma~\ref{lem:estimate-on-Sm}. They are random variables now. Since the distribution of a random variable has at most countably many atoms, there is a countable set $C\subset\R$ such that for every $c\notin C$, almost surely all $d_i$ and $e_i$ are nonzero. Fix $c\notin C$.
Applying Lemma~\ref{lem:estimate-on-Sm}, we see that it suffices to prove
\begin{align}
  \label{eq:statfirst}
\sum_{i=2}^{n-2}\Pp\{d_ie_i<0\}&\le\E\Sm_\delta(u,c-w_\delta),\\
\label{eq:statsecond}
\Pp\{e_id_{i+1}<0\}&\le M(f)\delta\qquad\text{for }2\le i\le n-2 .
\end{align}

Using Lemma~\ref{lem:estimate-on-Sm}\eqref{it:d_i_e_i_alpha_i}, stationarity of $f$, and its independence from $a_i$ and~$a_{i+1}$,
we obtain 
\[
\Pp\{d_ie_i<0\}=\E \alpha_i\bigl(D^-_\delta f(x_i)\bigr)=\E \alpha_i(w_\delta).
\]
Thus, we can use Lemma~\ref{lem:estimate-on-Sm}\eqref{it:sum_alpha} to estimate
\[
\sum_{i=2}^{n-2}\Pp\{d_ie_i<0\}= \E \sum_{i=2}^{n-2}\alpha_i(w_\delta)\le\E\Sm_\delta(u, c-w_\delta),
\]
establishing~\eqref{eq:statfirst}.

Let's prove~\eqref{eq:statsecond}.
For $A\in\R$ and $x\in\R$, let
\[
f_A(x)=f(x)+\frac{A}{\delta} x,
\]
and
\[
\beta(A)=
\Pp\bigl\{\Delta^-_\delta f_A(x)\,\Delta^-_\delta f_A(x+\delta)<0\bigr\}.
\]
 Stationarity of $f$ implies that $\beta(A)$ does not depend on $x$. With $A=a_{i+1}$ and $x=x_i$ we have $e_i=\Delta^-_\delta f_{A}(x_i)$ and $d_{i+1}=\Delta^-_\delta f_{A}(x_{i+1})$. Since $a_{i+1}$ is a function of $u$ and therefore independent of $f$,
\[
\Pp\{e_id_{i+1}<0\}=\E\beta(a_{i+1}).
\]
Therefore, it suffices to prove that $\beta(A)\le M(f)\delta$  for all $A\in\R$, so let's fix any $A$. For any $k\ge 2$ consider  $X=\{0,\delta,\ldots,k\delta\}$.  
Since $\Delta^-_\delta f_A(x)=A+\Delta^-_\delta f(x)$ for all $x\in\R$, we have
\[
\sum_{i=1}^{k-1}\ONE\bigl\{\Delta^-_\delta f_A(i\delta)\,\Delta^-_\delta f_A((i+1)
\delta)<0\bigr\}
\le \Sm(\Delta_X f_A)\le T(f_A,(-1,k\delta+1)).
\]
Taking expectations and using stationarity, we obtain
\begin{multline*}
(k-1)\beta(A)\le \Tm\big(f,-A/\delta,(-1,k\delta+1)) \\ = \Tm(f,-A/\delta,(0,k\delta+2))\le M(f)(k\delta+2).
\end{multline*}
Now~\eqref{eq:statsecond} follows by dividing by $k-1$ and letting $k\to\infty$.
\end{proof}

\subsection{Turning numbers under a kick}
\label{sec:tunring-under-a-kick}
Combining Lemmas~\ref{lem:shot-kicks} and~\ref{lem:add-kick-turning}, we can now obtain the main result of this section:

\begin{lemma}\label{lem:kick-turning}
Let $u:\R\to\R$ be a random function independent of $f_0$ and such that, almost surely, $u$ is right-continuous and $u-\id$ is nonincreasing. 

Let $L>1$ and $\tau\ge 0$ be such that
\begin{equation}
\label{eq:assumption-on-u}
\Tm\bigl(u,c,(0,L)\bigr)\le\tau L\qquad\text{for all }c<1.
\end{equation}
Let $\tilde u=u+f_0$. Then 
\begin{equation}\label{eq:kickstep}
\Tm\bigl(\tilde u,\tilde c,(0,L)\bigr)\le\bigl(M_\phi+(1-q)\tau\bigr)L\qquad\text{for all }\tilde c>-1 .
\end{equation}
\end{lemma}

\begin{proof}
Let's fix $L>1$. For $m$ large enough to ensure $\delta_m=L2^{-m}\le 1$,  consider the mesh $X_{\delta_m}$ on $I=(0,L)$ defined in~\eqref{eq:dyadic-mesh}.
Applying~Lemma~\ref{lem:add-kick-turning} along with Lemma~\ref{lem:shot-kicks}, we obtain that for almost every $\tilde c$ and all $m$,
\begin{equation}\label{eq:stat1}
\E\Sm_{\delta_m}(\tilde u,\tilde c)\le M_\phi L+\E\Sm_{\delta_m}(u,\tilde c-w_{\delta_m}).
\end{equation}
Let's take the limit of both sides as $m\to\infty$. By Lemma~\ref{lem:turning}\eqref{it:approx-by-mesh-2} and  the monotone convergence theorem, the l.h.s.\ of~\eqref{eq:stat1} converges to $\Tm(\tilde u,\tilde c,I)$. To estimate the r.h.s., by our assumption~\eqref{eq:assumption-on-u} on $u$, we first obtain 
\[
\E\Sm_{\delta_m}(u,c)\le\Tm(u,c,I)\le
\begin{cases}
\tau L,&c<1,\\
0,&c\ge1.
\end{cases}
\]
Since $u$ and $f_0$ are independent,
\[
\E\Sm_{\delta_m}(u,\tilde c-w_{\delta_m})\le \tau L\, \Pp\{\tilde c-w_{\delta_m}<1\}.
\]
Due to Lemma~\ref{lem:F}\eqref{lem:density-of-Nc}, with probability $1$,
$0\notin\Nc_{0,\omega}$, so that $w_{\delta_m}\to f'_0(0)$. Therefore, if $\tilde c>-1$, then 
\[
\limsup_{m\to\infty} \Pp\{\tilde c-w_{\delta_m}< 1\}
\le \Pp\{\tilde c-f'_0(0)\le 1\}
\le \Pp\{f'_0(0)\ge -2\}=1-q.
\]
Combining these, we obtain~\eqref{eq:kickstep} for almost all $\tilde c$. 
Choosing converging sequences of such values of $\tilde c$, using Lemma~\ref{lem:turning}\eqref{eq:lower-semic-T} and the Fatou lemma, we can extend~\eqref{eq:kickstep} to all $\tilde c>-1$.
\end{proof}


\section{Average turning numbers under an LO step}
\label{sec:turning-LO}
The following lemma describes what happens to turning numbers of the solution of the Burgers equation under one LO step: 

\begin{lemma}\label{lem:step}
Assume \eqref{cond:H}.  The right derivatives of $U$ and~$\LO V$ are well-defined on $\R$. We denote them by $u$ and $\hat u$. We also denote $f=F'$ and $\tilde u = u+f$.
These functions satisfy the following:
\begin{enumerate}[(a)]
\item \label{it:tilde-u} $\hat u(x)=x-Z^*(x)=\tilde u(Z^*(x))$ for all $x$.
\item \label{it:c-greater-1} If $c\ge1$, then $\hat u-c\id$ is nonincreasing, and $T(\hat u,c,I)=0$ for every interval $I$.
\item \label{it:c-less-1} If $c<1$ and $\tilde c=c/(1-c)$, then $\tilde c>-1$ and, for all $x_1<x_2$,
\[
T\bigl(\hat u,c,(x_1,x_2)\bigr)\le T\bigl(\tilde u,\tilde c,(Z^*(x_1),Z^*(x_2))\bigr).
\]
\end{enumerate}
\end{lemma}

\begin{proof}
First of all, under~\eqref{cond:H}, the right derivative of the concave function $z\mapsto U(z)-\frac12z^2$ is well-defined for all $z$. Thus, the right derivative $u$ of $U$ is well-defined and $u-\id$ is nonincreasing and right-continuous.  The same holds for the right derivative $\hat u$ of $\LO V$ by part~\eqref{it:semiconcavity-LO} of Lemma~\ref{lem:M}.

\eqref{it:tilde-u}. The first equality is part~\eqref{it:semiconcavity-LO} of Lemma~\ref{lem:M}.  Part~\eqref{it:UVdifferentiable} of Lemma~\ref{lem:M} implies that $U$ is differentiable at $z=Z^*(x)$, so $u(z)=U'(z)$, and 
\[\tilde u(z)=u(z)+f(z)=V'(z)=x-z.\]

\eqref{it:c-greater-1}.
 $\hat u(x)-c x=(1-c)x-Z^*(x)$, and $Z^*$ is increasing. Thus $\hat u(x)-c x$ is nonincreasing, so there are no turning points (part
\eqref{it:T-for-monotone} of Lemma~\ref{lem:turning}).

\eqref{it:c-less-1}. Let $z=Z^*(x)$. Applying \eqref{it:tilde-u} we obtain $x=z+\tilde u(z)$ and
\[
\hat u(x)-c x=(1-c)x-z=(1-c)\tilde u(z)-c z=(1-c)\bigl[\tilde u(z)-\tilde c z\bigr].
\]
Let $X=\{\xi_0<\dots<\xi_r\}\subset(x_1,x_2)$. By part~\eqref{it:monotonicity-M} of Lemma~\ref{lem:M}, $z(x_1)<z(\xi_0)<\dots<z(\xi_r)<z(x_2)$, and the increments of $\hat u-c\id$ along $X$ are the increments of $\tilde u-\tilde c\,\id$ along $z(X)$ multiplied by $1-c>0$.
\end{proof}

\section{The density of turning points. Proof of Lemma~\ref{lem:bound-on-Tm} }
\label{sec:density-turning}

The dynamics consists of alternating applications of kicks and LO steps.
In this section, we will combine estimates obtained in Sections~\ref{sec:tunring-under-a-kick} and~\ref{sec:turning-LO} for both of these phases.

\medskip

For $N\le -1$ we define the finite-horizon solutions by $U^N_N(x)=vx$ and then recursively
\[
U^N_{k+1}=\LO\bigl(U^N_k+F_k\bigr),\quad k\ge N.
\]
On $\EventGlobalSolution$, we can define $u^N_k$ as the right derivative of $U^N_k$. This is possible since 
a straightforward inductive argument using Lemma~\ref{lem:M}\eqref{it:semiconcavity-LO}
shows that $V^N_k=U^N_k+F_k$ satisfies \eqref{cond:H} for $k\ge N$.

Note that $U^N_0$ is the function appearing in part~\ref{B4} of Theorem~\ref{thm:B}.

\begin{lemma}\label{lem:rec}
For all $N\le -1$, $k\ge N$, $c\in\R$ and $L>1$,
\[
\Tm\bigl(u^N_k,c,(0,L)\bigr)\le \frac{M_\phi}{q}\,L .
\]
\end{lemma}

\begin{proof}
By induction in $k$, the function $u^N_k$ is right-continuous, $u^N_k-\id$ is nonincreasing (Lemma~\ref{lem:step}), $u^N_k$ is $\Gc_{k-1}$-measurable and hence independent of $f_k$, and the distribution of $\bigl(u^N_k(\cdot+w),f_k(\cdot+w)\bigr)$ does not depend on $w\in\R$.

Let
\[
\tau_k=\sup\bigl\{L^{-1}\,\Tm(u^N_k,c,(0,L)):\ c\in\R,\ L>1\bigr\},\qquad k\ge N .
\]
Then $\tau_N=0$, and it suffices to show that for all  $k\ge N$
\[
\tau_{k+1}\le b_k, 
\]
where $b_k= M_\phi+(1-q)\tau_k$. 

If $c\ge1$, then $\Tm(u^N_{k+1},c,(0,L))=0$ since $u^N_{k+1}-\id$ is nonincreasing.

Thus it suffices to  prove 
\begin{equation}
  \label{eq:induction-verif}
\Tm\bigl(u^N_{k+1},c,(0,L)\bigr)\le b_kL,\quad c<1,\ 
L>1.
\end{equation}

For $n\in\N$ and $0\le i<n$, let
\[
T_i=T\bigl(u^N_{k+1},c,(iL,(i+1)L)\bigr).
\]
Let $\tilde c=c/(1-c)$. Then $\tilde c>-1$. By Lemma~\ref{lem:turning}\eqref{it:T-union} and Lemma~\ref{lem:step}\eqref{it:c-less-1},
\begin{equation}\label{eq:sumTi}
\sum_{i=0}^{n-1}T_i\le T\bigl(u^N_{k+1},c,(0,nL)\bigr)\le T\bigl(\tilde u^N_k,\tilde c,(Z^*(0),Z^*(nL))\bigr),
\end{equation}
where $\tilde u^N_k=u^N_k+f_k$ is the velocity after the kick at time $k$. 
Let $\varepsilon>0$ and define the interval 
\[
I_n=\big(-\varepsilon nL,(1+\varepsilon)nL\big)
\]
and the event 
\[
G_n=\big\{(Z^*(0), Z^*(nL))\subset I_n\big\}.
\]
Since all the r.v.'s $T_i$ have the same distribution,
for every $K>0$,
\begin{equation}\label{eq:chain}
n\E[T_0\wedge K]=\E\sum_{i=0}^{n-1}(T_i\wedge K)
 \le\Tm(\tilde u^N_k,\tilde c,I_n)+nK\,\Pp(G_n^c).
\end{equation}
Here the inequality follows since 
on $G_n$, \eqref{eq:sumTi} and Lemma~\ref{lem:turning}\eqref{it:T-inclusion} imply
\[
\sum_{i=0}^{n-1}(T_i\wedge K)\le\sum_{i=0}^{n-1}T_i\le 
T\Big(\tilde u^N_k,\tilde c,(Z^*(0),Z^*(nL))\Big)\le T\bigl(\tilde u^N_k,\tilde c,I_n\bigr).
\]
Lemma~\ref{lem:kick-turning} is stated for $f_0$ and a function $u$ independent of $f_0$, but due to
stationarity in time, we can apply it to $f_k$ and $u^N_k$, and thus to
the first term on the r.h.s.~of~\eqref{eq:chain} and conclude that it is bounded by $b_k(1+2\eps)nL$.  Dividing by $n$, we obtain
\[
\E[T_0\wedge K]\le b_k(1+2\eps)L+K\Pp(G_n^c).
\]  
Since 
\begin{align*}
\Pp(G_n^c)&\le \Pp\{Z^*(0)\le -\eps nL\} 
+\Pp\{Z^*(nL)\ge (1+\eps)nL \}
\\ &\le \Pp\{Z^*(0)\le -\eps nL\} 
+\Pp\{Z^*(0)\ge \eps nL \}\to 0,\quad n\to\infty,
\end{align*}
letting $n\to\infty$ and then $\eps\to0$, we get $\E[T_0\wedge K]\le b_kL $ for all $K$. Letting $K\to\infty$, we obtain~\eqref{eq:induction-verif}, which completes the proof.
\end{proof}

\bpf[Proof of Lemma~\ref{lem:bound-on-Tm}] 
By Theorem~\ref{thm:B}\eqref{B4}, $u^N_0\to u_0$ on the dense set of continuity points of $u_0$. Lemma~\ref{lem:turning}
\eqref{it:approx-by-mesh}, Fatou's lemma, and Lemma~\ref{lem:rec} now imply
\[
\Tm\bigl(u_0,c,(0,L)\bigr)\le\liminf_{N\to-\infty}\Tm\bigl(u^N_0,c,(0,L)\bigr)\le\frac{M_\phi}{q}\,L .
\]
\epf   

\bibliographystyle{alpha}
\bibliography{Burgers}
\end{document}